\documentclass[a4paper,fleqn]{cas-sc}

\usepackage[numbers]{natbib}

\def\tsc#1{\csdef{#1}{\textsc{\lowercase{#1}}\xspace}}
\tsc{WGM}
\tsc{QE}

\newtheorem{theorem}{Theorem}
\newtheorem{lemma}[theorem]{Lemma}
\newtheorem{assumption}{Assumption}
\newtheorem{corollary}{Corollary}
\newtheorem{proposition}{Proposition}
\newproof{pf}{Proof}


\usepackage{graphicx}
\graphicspath{{images/}}
\DeclareGraphicsExtensions{.pdf,.jpeg,.png}
\usepackage{pgfplots}
\usepackage{tuda-pgfplots}
\usepackage[font=footnotesize]{caption}
\usepackage{subcaption}
\usepackage{tikz}
\usepackage{tikz-cd}
\usetikzlibrary{arrows,cd,external}
\usepackage{siunitx}
\usepackage[nolist]{acronym}

\pgfplotsset{compat=1.18}
\newcommand{\bT}{\mathbf{T}}
\newcommand{\bJ}{\mathbf{J}}

\newcommand{\bA}{\mathbf{A}}
\newcommand{\bB}{\mathbf{B}}
\newcommand{\bt}{\mathbf{t}}

\newcommand{\be}{\mathbf{e}}
\newcommand{\bn}{\mathbf{n}}
\newcommand{\bx}{\mathbf{x}}
\newcommand{\by}{\mathbf{y}}
\newcommand{\bu}{\mathbf{u}}
\newcommand{\bv}{\mathbf{v}}
\newcommand{\bV}{\mathbf{V}}

\newcommand{\Om}{\Omega}
\renewcommand{\i}{\mathrm{j}}
\def\div{{ \rm div\,}}
\def\grad{{\bf grad\,}}
\def\curl{{\bf curl\,}}

\newcommand{\Hcurl}{H(\curl;\,\Om)}

\def\Hograd{{\bf H}_0({\bf grad};\Om)\,}
\def\Hocurl{{\bf H}_0({\bf curl};\Om)\,}

\newcommand{\G}{\mathcal{G}}
\newcommand{\bS}{\mathbf{S}}

\AtBeginDocument{

}

\begin{document}
\let\WriteBookmarks\relax
\def\floatpagepagefraction{1}
\def\textpagefraction{.001}

\shorttitle{Isogeometric Volume Integral Method for Eddy Currents}    

\shortauthors{M. Backmeyer et~al.}  

\title [mode = title]{Higher-Order Isogeometric Discretization of Volume Integral Equations for Eddy Current
Problems}  

\author[1,2]{Merle Backmeyer}

\cormark[1]

\ead{merle.backmeyer@tu-darmstadt.de}

\affiliation[1]{organization={Computational Electromagnetics Group, Technical University of Darmstadt},
city={Darmstadt},
postcode={64289}, 
country={Germany}}

\credit{Conceptualization, Data curation, Formal analysis, Investigation, Methodology, Software, Validation, Visualization, Writing -- original draft}

\author[1]{Nadine Seif}

\credit{Formal analysis, Investigation, Methodology, Software, Visualization, Writing -- original draft}

\author[2]{Brahim Ramdane}

\affiliation[2]{organization={Univ. Grenoble Alpes, CNRS, Grenoble INP, G2Elab},
city={Grenoble},
postcode={38000}, 
country={France}}

\cortext[1]{Corresponding author}

\fntext[1]{}
\credit{Conceptualization, Funding acquisition, Investigation, Methodology, Supervision, Writing -- review \& editing}

\author[2]{Olivier Chadebec}

\credit{Supervision, Writing -- review \& editing}

\author[1]{Sebastian Schöps}
\credit{Conceptualization, Funding acquisition, Investigation, Methodology, Supervision, Writing -- review \& editing}

\begin{abstract}
This paper proposes a higher order discretization of the electric field integral equation for eddy current problems based on isogeometric analysis. The method combines higher order function spaces and geometry modeling via spline mappings, which is exact in many cases. The formulation uses the current vector potential to enforce the solenoidal condition of the current density. A tree-cotree gauge and, for multiply connected domains, cohomology generators are determined on the linear control mesh. Singular integrals are treated by the Duffy transformation. Well-posedness of the continuous problem is shown for the formulation based on the current vector potential $\bT$, and error estimates are derived for the approximation with spline spaces on simply connected domains. The obtained rates are the same as for differential methods, i.e., the current density the error in the current density is $O(h^p)$ for spline basis functions of degree~$p$. Numerical experiments on a conducting sphere confirm the derived rates. The higher-order discretization reduces the number of degrees of freedom by several orders of magnitude, which is important for integral methods because of their dense matrices. The topology treatment is validated on the TEAM7 problem, where the computed results agree well with measurements.
\end{abstract}


\maketitle

\acresetall \section{Introduction}
\label{sec:introduction}
The \ac{VIM} has a long history in computational electromagnetics, originating from early circuit-oriented formulations such as the \ac{PEEC} method of Ruehli \cite{Ruehli_1974aa}. Their application to eddy-current problems was investigated by Biddlecombe et al. \cite{Biddlecombe_1976aa}. Albanese and Rubinacci later introduced an edge-element-based integral formulation for three-dimensional eddy-current computation \cite{Albanese_1988aa}.
The governing equation is referred to as the \ac{EFIE}.
The main advantage of VIM is that no mesh of the air domain is required, which leads to fewer unknowns and simpler mesh construction. This is achieved by using the Biot-Savart law as a non-local constitutive relation. 
Compared to other established methods such as the \ac{FEM}, \ac{VIM} also introduces two challenges. The matrix assembly requires the evaluation of singular integrals, and the resulting system matrix is dense. Compression algorithms such as the \ac{FMM} or \ac{ACA} alleviate the latter problem and have renewed the interest in integral formulations~\cite{Rubinacci_2004aa,Siau_2015aa,Dolz_2016aa,Vacalebre_2023aa}.
Passarotto et al. summarize the state of the art of \ac{VIM} in a recent publication~\cite{Passarotto_2022aa}. They introduce uniform volume basis functions that give the same results as Rao-Wilton-Glisson functions on tetrahedral meshes, but allow a faster construction of the inductance matrix, a new compression technique and extend to polyhedral elements. 
The formulation based on a current vector potential requires cohomology generators for conductors that are not simply connected~\cite{Bettini_2017aa}, and efficient algorithms for their computation have been developed~\cite{Dlotko_2017aa}. Recently, an open-source code for that formulation based on lowest-order basis functions has been released~\cite{Mayr_2026aa, Mayr_2026ab}. 
The \ac{VIM} has been used for demanding applications such as high-temperature superconductor modeling, fusion devices and nondestructive testing \cite{Rozier_2019ab, Bettini_2015aa, Knopp_2006aa}. It is an established alternative to \ac{FEM} for eddy current problems. 
In contrast to \ac{FEM}, however, its potential for higher-order discretizations has barely been exploited. While higher-order discretizations are well established in \ac{FEM} for eddy current problems~\cite{Ledger_2010aa, Khebir_2018aa, Kapidani_2024aa}, this is not yet the case for \ac{VIM}. Existing approaches include a high-order Nyström discretization~\cite{Young_2013aa} and a discontinuous Galerkin discretization~\cite{Torosyan_2026ab}. Very recently, a hybrid formulation based on the current density was proposed for classical higher-order finite elements~\cite{Kumar_2026aa}. In the wider context of electromagnetics, there are few works on higher-order conforming Galerkin \ac{VIM}, mostly developed for full wave problems.
Using the higher-order hierarchical Legendre basis functions of~\cite{Jorgensen_2004aa} together with higher-order curvilinear geometry elements, higher convergence rates were obtained for cubic basis~\cite{Kim_2004ab}, although the rates were not quantified. With the higher-order basis used in~\cite{Cai_2015aa}, comparable accuracy to conventional low-order integral methods was obtained with coarser meshes and fewer unknowns, which reduced memory and CPU usage. Similar results were observed for higher-order interpolatory basis~\cite{Tao_2014aa}.
These works demonstrate numerically that higher convergence rates are possible with high-order discretizations and that fewer unknowns suffice for the same accuracy. This is particularly attractive for integral methods, whose computational effort scales strongly with the number of unknowns, and motivates higher-order discretizations also for eddy-current problems. However, all of them lack a theoretical analysis of the convergence rates. Previous works also identify challenges that must be met to realize the advantages: accurate evaluation of singular integrals and a higher-order geometry representation. Eddy current problems add a further challenge: for conductors with non-trivial topology, cohomology generators must be determined. 

The authors' work is a contribution closing these gaps. This paper introduces a higher-order discretization of the \ac{EFIE} based on the current vector potential, with the use of \ac{IGA}. \ac{IGA} was introduced in~\cite{Hughes_2005aa} to bridge computational mechanics and CAD by using the spline basis functions of CAD systems for the analysis itself. The analysis mesh then represents the geometry exactly. \ac{IGA} is built on splines as fundamental functions, which are used for higher-order geometry modeling and for higher-order bases fulfilling the de Rham sequence~\cite{Buffa_2019ac}. It is well established in differential methods and in \acp{BEM}~\cite{Bontinck_2017ag, Kapidani_2024aa,Simpson_2012aa,Dolz_2020ab}. Advantages are the exact geometry representation for many domains and a higher accuracy per \ac{DoF} was shown for an isogeometric approach compared to a parametric higher-order Raviart-Thomas approach in the context of \ac{BEM}~\cite{Dolz_2020aa}. The density of \ac{VIM} matrices also changes the usual comparison between \ac{IGA} and conventional \ac{FEM}. Higher order and higher-continuity spline bases widen the support of the basis functions and thus increase the bandwidth of sparse \ac{FEM} matrices \cite{Evans_2009aa}. In a \ac{VIM}, however, the principal interaction matrix is already dense. The loss of sparsity is therefore not the decisive penalty it would be in a differential formulation. 
The formulation is based on the current vector potential, and this choice is discussed in \autoref{sec:formulation}.
We will prove well-posedness, estimate the convergence rates and show numerically that the rates known from differential methods also hold here for the integral operator. While analytical strategies exist for the quadrature of singular integrals at low order~\cite{Fabbri_2009aa}, a numerical strategy is needed at higher-order. Here, the Duffy transformation~\cite{Duffy_1982aa} is applied to all singular element interactions.Multiply connected domains require topological information. We will show that, owing to favorable properties of \ac{IGA}, the cohomology generators can be identified on a low-order control mesh. This has been analyzed for differential methods in~\cite{Kapidani_2024aa} and is transferred here to integral equations.

The paper is structured as follows: In \autoref{sec:VIM}, the volume integral formulation for eddy current problems is derived. The principles of isogeometric analysis are recalled in \autoref{sec:IGA}. \autoref{sec:IGAVIM} presents the core of this work. The isogeometric discretization is applied to the integral formulation, and all ingredients of the higher-order problem, namely tree-cotree gauging, cohomology computation and the Duffy transformation, are presented together with a theoretical derivation of well-posedness and of the expected convergence rates. The theory is verified by numerical examples in \autoref{sec:results}. Finally, \autoref{sec:conclusions} summarizes the work.

\section{Volume integral method for eddy current problems}
\label{sec:VIM}
First, the volume integral formulation for eddy current problems is derived, and then relevant properties are discussed.
We consider a non-magnetic conducting body $\Om \subset \mathbb{R}^3$ with constant electrical resistivity 
$\rho$ and the magnetic permeability of vacuum $\mu_0$, embedded in free space $\mathbb{R}^3 \setminus \overline{\Omega}$. $\Om$ is assumed to be a compact manifold with arbitrary topology, i.e. it may have handles~\cite{Bettini_2017aa,Passarotto_2022aa}. We start from Maxwell’s equations and adopt the magnetoquasistatic approximation, in which the displacement current is neglected. Since $\div \bB_\mathrm{tot}(\bx,t) = 0$ holds at all points $\bx\in \mathbb{R}^3$ and for all times $t$ for the total magnetic flux density $\bB_\mathrm{tot}$, we introduce the magnetic vector potential with $\bA_\mathrm{tot}(\bx,t)$ as $\bB_\mathrm{tot} = \curl \bA_\mathrm{tot}$. The total magnetic vector potential $\bA_\mathrm{tot}(\bx,t) = \bA_\mathrm{s}(\bx,t) + \bA(\bx,t)$ is the sum of a time-varying source field $\bA_\mathrm{s}(\bx,t)$, generated by an impressed coil current $\bJ_\mathrm{s}(\bx,t)$ nd the unknown contribution $\bA(\bx,t)$ caused by the induced eddy currents $\bJ(\bx,t)$ inside $\Om$. The relationship between the eddy currents and the resulting magnetic reaction is described by $\bA(\bx,t) = \mathcal{G}(\bJ(\cdot,t))(\bx)$ for $\bx\in\mathbb{R}^3$, where the linear integral operator $\mathcal{G}$ is defined by
\begin{equation}
    \label{eq:biotsavart}
	\mathcal{G}(\bJ(\cdot,t))(\bx) = \mu_0 \int_\Om \bJ(\by,t)\,k(\bx,\by)\,\mathrm{d}\Omega(\by)
\end{equation}
with the kernel 
\begin{equation}
	k(\bx,\by) = \frac{1}{4\pi\|\bx-\by\|}
\end{equation}
being the free-space fundamental solution of the Laplace equation~\cite[Sec. 5.4]{Jackson_1998aa}. This is also known as the Biot-Savart law. The kernel is unbounded for $\bx=\by$, but its singularity of order $\|\bx-\by\|^{-1}$ is integrable in three dimensions. The kernel is therefore weakly singular, and so is the integral operator $\mathcal{G}$~\cite{Kress_2014aa}.

In this paper, the focus is on the spatial discretization, and discuss only frequency domain, where the time derivative becomes a multiplication by $\i\omega$. We assume a time-harmonic source field with angular frequency $\omega$. We write the fields in terms of phasors, for example
\begin{equation*}
	\bA_\mathrm{s}(\bx,t) = \operatorname{Re}\{\underline{\bA}_\mathrm{s}(\bx)\,e^{\i\omega t}\}.
\end{equation*}
In the following, we drop the underline and the for dependency on $\bx$ for all complex amplitudes to support readability whenever possible. Faraday's law then reads
\begin{equation*}
\curl(\mathbf{E}+\i \omega \bA_\mathrm{tot})=0.
\end{equation*}
A curl-free field can be written as the gradient of a scalar potential $\varphi$, so that $\mathbf{E}+\i\omega\bA_\mathrm{tot}=-\grad\varphi$. Inserting the decomposition of $\bA_\mathrm{tot}$, the vector potential integral and the material law $\mathbf{E}=\rho\bJ$ yields the \ac{EFIE}~\cite{Passarotto_2022aa}
\begin{equation*}
	\rho \bJ + \i \omega \frac{\mu_0}{4\pi} \int_\Omega \frac{\bJ(\by)}{\|\bx-\by\|} \mathrm{d}\Omega + \grad \varphi = -\i\omega \bA_\mathrm{s}.
\end{equation*}
Complementing this with the continuity equation $\div\bJ=0$ and boundary conditions ensuring that the current stays inside the conducting domain, the unknown current density $\bJ$ is sought such that
\begin{alignat}{2}
		\rho\, \bJ 	+ \i\omega\, \mathcal{G}(\bJ) + \grad \varphi	&= -\i \omega \bA_\mathrm{s}, \quad 	& \text{in } \Omega, \label{eq:EFIE}\\
		\div \bJ &= 0, \quad& \text{in } \Omega, \label{eq:divJ}\\
		\bJ \cdot \bn &= 0, \quad & \text{on } \partial\Omega, \label{eq:bc}
\end{alignat}
where $\bn$ denotes the outward unit normal on $\partial\Omega$. We refer to this as the $\bJ$-$\varphi$-formulation, following~\cite{Lucchini_2021aa}.

Let $L^2(\Om)^3$ denote the space of square-integrable complex-valued vector fields with the inner product 
$(\bu,\bv)=\int_\Om \bu\cdot\overline{\bv}\,\mathrm{d}\Omega$,~see \cite{Monk_2003aa}. We define
\begin{alignat*}{2}
H(\grad;\Om)       &= \{\psi\in L^2(\Om) : \grad \psi\in L^2(\Om)^3\}, &\qquad 
H^1_\ast(\grad;\Om)  &= \{\psi\in H(\grad;\Om) : \textstyle\int_\Om \psi\,\mathrm{d}\Omega = 0\},\\[1ex]
H(\div;\Om)    &= \{\bv\in L^2(\Om)^3 : \div\bv\in L^2(\Om)\}, &\qquad
H_0(\div;\Om)  &= \{\bv\in H(\div;\Om) : \bv\cdot\bn = 0 \text{ on } \partial\Om\},\\[1ex]
H(\curl;\Om)   &= \{\bv\in L^2(\Om)^3 : \curl\bv\in L^2(\Om)^3\}, &\qquad
H_0(\curl;\Om) &= \{\bv\in H(\curl;\Om) : \bv\times\bn =0 \text{ on } \partial\Om\}.
\end{alignat*}
Since $\varphi$ is only defined up to a constant, we fix it by requiring $\varphi\in H^1_\ast(\Om)$, i.e.\ zero mean.
Multiplying \eqref{eq:EFIE} by a test function $\bv\in H_0(\div;\Om)$, integrating over $\Om$
and using $\bv\cdot\bn=0$ in the integration by parts of the gradient term gives the
weak formulation: find $(\bJ,\varphi)\in H_0(\div;\Om)\times H^1_\ast(\Om)$ such that
\begin{align}
	\int_\Om \rho\,\bJ\cdot\overline{\bv}\,\mathrm{d}\Omega
	+ \i\omega\,\frac{\mu_0}{4\pi}\int_\Om\!\int_\Om
	\frac{\bJ(\by)\cdot\overline{\bv(\bx)}}{\|\bx-\by\|}\,\mathrm{d}\Omega(\by)\,\mathrm{d}\Omega(\bx)
	- \int_\Om \varphi\,\overline{\div\bv}\,\mathrm{d}\Omega
	&= -\i\omega\int_\Om \bA_\mathrm{s}\cdot\overline{\bv}\,\mathrm{d}\Omega,
	\label{eq:weak1}\\
	\int_\Om \div\bJ\,\overline{q}\,\mathrm{d}\Omega &= 0
	\label{eq:weak2}
\end{align}
for all $\bv\in H_0(\div;\Om)$ and all $q\in H^1_\ast(\Om)$.
Equivalently, $\varphi$ can be eliminated by seeking $\bJ$ in the divergence-free subspace $\bV=\{\bv\in H_0(\div;\Om):\div\bv=0\}$, which yields: find $\bJ\in\bV$ such that
\begin{equation}
	\label{eq:weakdivfree}
	\int_\Om \rho\,\bJ\cdot\overline{\bv}\,\mathrm{d}\Omega
		+ \i\omega\,\frac{\mu_0}{4\pi}\int_\Om\!\int_\Om \frac{\bJ(\by)\cdot\overline{\bv(\bx)}}{\|\bx-\by\|}\,\mathrm{d}\Omega(\by)\,\mathrm{d}\Omega(\bx)
		= -\i\omega\int_\Om \bA_\mathrm{s}\cdot\overline{\bv}\,\mathrm{d}\Omega
	\qquad \forall\,\bv\in\bV.
\end{equation}
\subsection{Properties of the integral formulation}
Looking at the weak formulation, several properties of the volume integral equations become evident:
The problem is posed only on the conducting domain. The surrounding free space enters through the kernel $k$, so neither the air region nor an artificial outer boundary needs to be meshed. This simplifies the mesh construction, in particular for thin air gaps, and it reduces the number of unknowns compared to differential methods \cite{Mayr_2026ab}.
The double integral in \eqref{eq:weak1} couples every point $\bx\in\Om$ with every point $\by\in\Om$, since the kernel $k(\bx,\by)$ does not vanish for any pair of points. After discretization, every basis function therefore interacts with every other one, and the system matrix is dense~\cite[Remark 4.1.23.]{Sauter_2011aa}. For $N$ degrees of freedom (\acp{DoF}), storing the matrix requires $\mathcal{O}(N^2)$ memory, a matrix-vector product costs $\mathcal{O}(N^2)$ operations and a direct factorization $\mathcal{O}(N^3)$, which limits the size of tractable problems. Compression algorithms, such as the fast multipole method \cite{Greengard_1987aa} or hierarchical matrices with adaptive cross approximation \cite{Hackbusch_1999aa,Bebendorf_2000aa}, reduce the cost of the matrix-vector product to almost linear in $N$. This paper investigates an additional strategy by lowering $N$ for a given accuracy.  Higher-order field discretizations can reach a given accuracy with fewer \acp{DoF} when the solution is sufficiently smooth~\cite{Dolz_2020aa}. Moreover, the exact geometry representation by NURBS mapping avoids geometry approximation errors and can reduce the number of elements needed to resolve curved boundaries~\cite{Hughes_2005aa}. Combining higher-order bases with compression techniques remains to be investigated.
The integral operator is  weakly singular for $\bx=\by$, so the quadrature of the matrix entries requires special treatment when the supports of the test and basis function coincide or touch. If the discrete space is spanned by constant or linear basis functions, semi-analytical formulas have been derived and applied~\cite{Fabbri_2008aa, Fabbri_2009aa, Passarotto_2022aa}. For higher-order basis functions, such semi-analytical formulas do not exist. Other techniques such as singularity extraction or domain transformation have been proposed to enable the numerical evaluation of singular integrals~\cite{Herschlein_2002aa}. In this work, we apply the Duffy transformation, that transforms the domain such that the Jacobian of the mapping cancels the singular variable~\cite{Duffy_1982aa,Chernov_2013aa}. It is presented in more detail in \autoref{sec:integrals}.
\subsection{Enforcing the solenoidal condition}
\label{sec:solenoidal}
The solenoidal condition \eqref{eq:divJ} can be enforced in several ways. One option is the saddle-point formulation, in which the scalar potential $\varphi$ acts as a Lagrange multiplier for the constraint~\cite{Lucchini_2021aa}. This is the $\bJ$-$\varphi$-formulation. Another option is to interpret the problem \eqref{eq:weakdivfree} as an electric circuit if the current density is assumed to be uniform within each cell. The first term represents partial resistances, while the second accounts for self- and mutual inductances. This approach is followed on the classical  \ac{PEEC} method which is based on orthogonal Manhattan meshing, but has been extended to unstructured meshes~\cite{Antonini_2023aa}. For low-order Raviart-Thomas basis functions on tetrahedral elements, the equivalence between the volume integral formulation and the circuit has been established in~\cite{Passarotto_2022aa}. For these functions, $\div\bJ=0$ implies a constant current density inside each element. The solenoidal condition is then enforced by means of \ac{MCA}~\cite{Nguyen_2012ab}. We refer to it as $\bJ$-formulation. A third option is the current vector potential $\bT$~\cite{Albanese_1988aa}. We set $\bJ = \curl\bT$ with $\bT\in H_0(\curl;\Om)$. Then $\div\bJ=0$ holds by construction, and $\bJ\cdot\bn=0$ on $\partial\Om$ follows from $\bT\times\bn=0$. Testing \eqref{eq:weak1} with $\curl\bS$, $\bS\in H_0(\curl;\Om)$ instead, makes the gradient term vanish, because $\div\curl\bS=0$ and $\curl\bS\cdot\bn=0$ on $\partial\Om$. The weak formulation \eqref{eq:weak1}--\eqref{eq:weak2} reduces to the $\bT$-formulation: Find $\bT \in H_0(\curl;\Om)$ such that
\begin{equation}
\label{eq:weak_T}
\int_{\Om} \rho\,\curl\bT \cdot \overline{\curl \bT'} \,\mathrm{d}\Omega
+ \i\omega \int_{\Om}\mathcal{G}(\curl\bT) \cdot \overline{\curl\bT'}\,\mathrm{d}\Omega
= -\i\omega\int_{\Om} \bA_\mathrm{s} \cdot \overline{\curl\bT'} \,\mathrm{d}\Omega
\end{equation}
for all $\bT' \in H_0(\curl;\Om)$.

\subsection{Well-posedness of the $\bT$-formulation}
\label{sec:well-posedness}
To the best of our knowledge, a mathematical analysis of the volume integral $\bT$-formulation for eddy current problems, in particular for higher-order discretizations, is still missing. For related integral equations, several analytical results are available. For wave problems, Fredholm theory combined with uniqueness is a classical tool~\cite{Costabel_2010aa}. For the magnetostatic volume integral equation, well-posedness was shown in~\cite{Friedman_1980aa} for strongly monotone material laws, exploiting the positivity of the integral operator. We show in the following that~\eqref{eq:weak_T} is well-posed on bounded Lipschitz domains with connected boundary. Coercivity stems from the resistivity, while the self-adjoint integral operator does not contribute to the real part.
\begin{assumption}\label{ass:basic}
		Let $\Om\subset\mathbb{R}^3$ be a bounded, simply connected conducting Lipschitz domain with connected boundary $\Gamma$. The resistivity satisfies $\rho\in C^\infty(\Om)$ and $\rho\ge\rho_0>0$ a.e., and the source satisfies $\bA_\mathrm{s}\in L^2(\Om)^3$.
	\end{assumption}
    
For a simply connected domain with connected boundary, $\mathbf{T}$ is determined only up to $W:=\nabla H_0^1(\Om)$ and $W$ is exactly the kernel of the $\curl$-operator on $H_0(\curl;\Om)$. We fix the representative by taking $\bT$ from the orthogonal complement
	\begin{equation}
		V:=W^{\perp}\subset H_0(\curl;\Om),\qquad
		H_0(\curl;\Om)=W\oplus V .
	\end{equation}
	Since $\curl\mathbf w=0$ for $\mathbf w\in W$, orthogonality in $H(\curl)$ and in $L^2$ coincide, hence
	\begin{equation}\label{eq:Vdef}
		V=\{\bS\in H_0(\curl;\Om):\ (\bS,\nabla\varphi)_{L^2}=0\ \ \forall\varphi\in H_0^1(\Om)\}
		=\{\bS\in H_0(\curl;\Om):\ \div\bS=0\},
	\end{equation}
where the second equality uses the density of $C_0^\infty(\Om)$ in $H_0^1(\Om)$. $V$ is an orthogonal complement, hence closed, and a Hilbert space equipped with the	$H(\curl)$ inner product.
	
	\begin{lemma}[Curl norm on $V$]\label{lem:V}
		There is $C_V>0$ such that for all $\bS\in V$
		\begin{equation}\label{eq:pf}
			\|\curl\bS\|_{L^2}\le\|\bS\|_{H(\curl)}\le C_V\|\curl\bS\|_{L^2}.
		\end{equation}
		Hence $\|\curl\cdot\|_{L^2}$ is a norm on $V$ equivalent to $\|\cdot\|_{H(\curl)}$.
	\end{lemma}
	\begin{pf}
		The lower bound follows from the definition of the graph norm. Let
		$\bS\in V$. By~\eqref{eq:Vdef}, $\bS\in H_0(\curl;\Om)\cap H(\div;\Om)$
		with $\div\bS=0$. The Friedrichs inequality
		$\|\bv\|_{L^2}\le C(\|\curl\bv\|_{L^2}+\|\div\bv\|_{L^2})$ on this space
		\cite[Lemma 3.4]{Girault_1986aa}, \cite[Thm.~30(ii)]{Schoberl_2009aa}
		gives $\|\bS\|_{L^2}\le C\|\curl\bS\|_{L^2}$. With $C_V:=(1+C^2)^{1/2}$,
		$$
		\|\bS\|_{H(\curl)}^2=\|\bS\|_{L^2}^2+\|\curl\bS\|_{L^2}^2\le C_V^2\|\curl\bS\|_{L^2}^2 .
		$$
	\end{pf}

For $\bT,\bS\in H_0(\curl;\Om)$ let
	\begin{equation}
		a(\bT,\bS):=(\rho\curl\bT,\curl\bS)+\mathrm j\omega\mu_0(\G\curl\bT,\curl\bS),\qquad F(\bS):=-\mathrm j\omega(\bA_\mathrm{s},\curl\bS).
	\end{equation}
Both depend only on $\curl\bT$ and $\curl\bS$, so they are well defined on $V$. The variational problem is:  find $\bT\in V$ with
	\begin{equation}\label{eq:weak}
		a(\bT,\bS)=F(\bS)\qquad\forall\, \bS\in V.
	\end{equation}
To show that \eqref{eq:weak} is well-posed, we first state boundedness of $a$, $\mathcal{G}$ and the linear functional $F$, as well as coercivity of $a$ and self-adjointness of $\mathcal{G}$.
\begin{lemma}[Boundedness and self-adjointness of $\mathcal{G}$]
		\label{lem:G}
		$\mathcal{G}$ is a Hilbert-Schmidt operator and therefore bounded~\cite[Lemma 8.20]{Renardy_2004aa}. It is self-adjoint on $L^2(\Om)^3$, in particular $(\G f,f)\in\mathbb{R}$.
	\end{lemma}
    \begin{pf}
        For boundedness, check~\cite[Lemma 8.20]{Renardy_2004aa}. Since the kernel is real and symmetric, $\mathcal{G}$ is self-adjoint by Fubini.
    \end{pf}
    \begin{lemma}[Boundedness and coercivity of $a$ and $F$]
		\label{lem:ab}
		Let $C_a:=\|\rho\|_{L^\infty}+\omega\mu_0\|\G\|$ and $c_0:=\rho_0C_V^{-2}$,
		with $C_V$ from Lemma~\ref{lem:V}. Then for all $\bT,\bS\in V$
		$$
		|a(\bT,\bS)|\le C_a\|\curl\bT\|_{L^2}\,\|\curl\bS\|_{L^2},\qquad
		\operatorname{Re}\{a(\bT,\bT)\}\ge\rho_0\|\curl\bT\|_{L^2}^2\ge c_0\|\bT\|_{H(\curl)}^2,
		$$
		and $|F(\bS)|\le\omega\|\bA_\mathrm{s}\|_{L^2}\,\|\curl\bS\|_{L^2}$ for all $\bS\in V$.
	\end{lemma}
	\begin{pf}
		Boundedness of $a$ follows from Cauchy--Schwarz and $\|\G\|<\infty$ (Lemma~\ref{lem:G}). Also according to the same Lemma, $\operatorname{Re}\{\mathrm \i\omega\mu_0(\G f,f)\}=0$, so $\operatorname{Re}\{a(\bT,\bT)\}=\operatorname{Re}\{(\rho\curl\bT,\curl\bT)\}\ge\rho_0\|\curl\bT\|_{L^2}^2$.
		The last inequality is Lemma~\ref{lem:V}. For $F$, the Cauchy--Schwarz inequality gives, for all 
		$\bS\in V$,
		$$
		|F(\bS)|=\omega\,|(\bA_\mathrm{s},\curl\bS)|\le\omega\,\|\bA_\mathrm{s}\|_{L^2}\,\|\curl\bS\|_{L^2}
		\le\omega\,\|\bA_\mathrm{s}\|_{L^2}\,\|\bS\|_{H(\curl)},
		$$
		where the last step is the lower bound in Lemma~\ref{lem:V}. Hence $F$ is a
		bounded conjugate-linear functional on $V$ with
		$\|F\|_{V'}\le\omega\|\bA_\mathrm{s}\|_{L^2}$, since $\bA_\mathrm{s}\in L^2(\Om)^3$ (Assumption~\ref{ass:basic}). 
	\end{pf}

Now we can show well-posedness of the variational formulation~\eqref{eq:weak}.	
	\begin{theorem}[Well-posedness]\label{thm:wp}
		Problem~\eqref{eq:weak} has a unique solution $\bT\in V$. Moreover,
		$$
		\|\bJ\|_{L^2}\le\frac{\omega}{\rho_0}\|\bA_\mathrm{s}\|_{L^2},\qquad
		\|\bT\|_{H(\curl)}\le\frac{C_V\,\omega}{\rho_0}\|\bA_\mathrm{s}\|_{L^2}.
		$$
        It also holds more general that 
		\begin{equation}
			\label{eq:testH0}
			a(\bT,\bS)=F(\bS) \quad \forall \,\bS\in H_0(\curl;\Om).
		\end{equation}
	\end{theorem}
	\begin{pf}
		  Lemma~\ref{lem:ab} gives boundedness and coercivity
		of $a$ and boundedness of $F$ on $V$, so the Lax--Milgram theorem yields a
		unique $\bT\in V$. Testing with $\bS=\bT$ gives
		$\rho_0\|\bJ\|_{L^2}^2\le\operatorname{Re}\{a(\bT,\bT)\}=\operatorname{Re}\{F(\bT)\}\le\omega\|\bA_\mathrm{s}\|_{L^2}\,\|\bJ\|_{L^2}$, which is the bound for $\bJ$. The bound for $\bT$ follows from Lemma~\ref{lem:V}. For the last claim, write $\bS\in H_0(\curl;\Om)$ as $\bS=\bS_V+\mathbf w$ with
		$\bS_V\in V$ and $\mathbf w\in W$. Since $\curl\mathbf w=0$, and $a$ and $F$ depend on
		the test function only through its curl, $a(\bT,\mathbf w)=0=F(\mathbf w)$, hence
		$a(\bT,\bS)=a(\bT,\bS_V)=F(\bS_V)=F(\bS)$.
	\end{pf}

Tree-cotree gauging is a known remedy to remove the nullspace of the $\operatorname{curl}$-operator in the discrete setting~\cite{Manges_1995aa}. 
For multiply connected domains, $\curl\bT$  no longer describes all admissible fields. Admissible fields are those with $\div\bJ=0$ in $\Om$ and $\bJ\cdot\bn=0$ on $\partial\Om$. Fields of the form $\curl\bT$ with $\bT\in H_0(\curl;\Om)$ form a subspace of these, and the missing part is finite-dimensional with dimension equal to the number of independent non-contractible loops in $\Om$ (the first Betti number, i.e.\ the number of handles for a domain in $\mathbb{R}^3$) \cite[Sect. 5.2]{Bossavit_1998aa}. Physically, these are currents circulating through a handle, which cannot be expressed as the curl of a potential vanishing tangentially on $\partial\Om$. They have to be added explicitly as additional basis functions, for which the topology of $\Om$ must be computed. This is the purpose of the cohomology computation in~\cite{Bettini_2017aa}. Cohomology computation is also required in differential finite element formulations of eddy current problems with mixed or potential formulations. A large body of theory exists and recent work has improved their efficiency~\cite{Dlotko_2017aa}. In \autoref{sec:formulation}, we discuss which options are suitable for higher-order discretizations and explain why in this work we adopted the $\bT$-formulation. Therefore, also more details about tree-cotree gauging and cohomology computations are given in \autoref{sec:tree_cotree} and \autoref{sec:multiply}, in particular how they can be applied to higher-order discretizations. Before that, we will give an introduction to isogeometric analysis, which will serve as higher-order discretization method.
 
\section{Isogeometric analysis}
\label{sec:IGA}
First, we recall the tensor-product spline spaces that form a discrete de Rham sequence, together with the commuting isomorphisms relating them to lowest-order finite element spaces on structured hexahedral grids \cite{Buffa_2011aa,Buffa_2014ac}. Next, we describe their extension to multi-patch geometries. The section concludes with the discretization of the variational formulations of \autoref{sec:VIM} using these spaces.

\subsection{Spline complex on single-patch domains}
\label{sec:IGA_sp}
\begin{figure}
			\centering
			\includegraphics[trim=2cm 2.5cm 1cm 2cm, clip, width=0.7\textwidth]{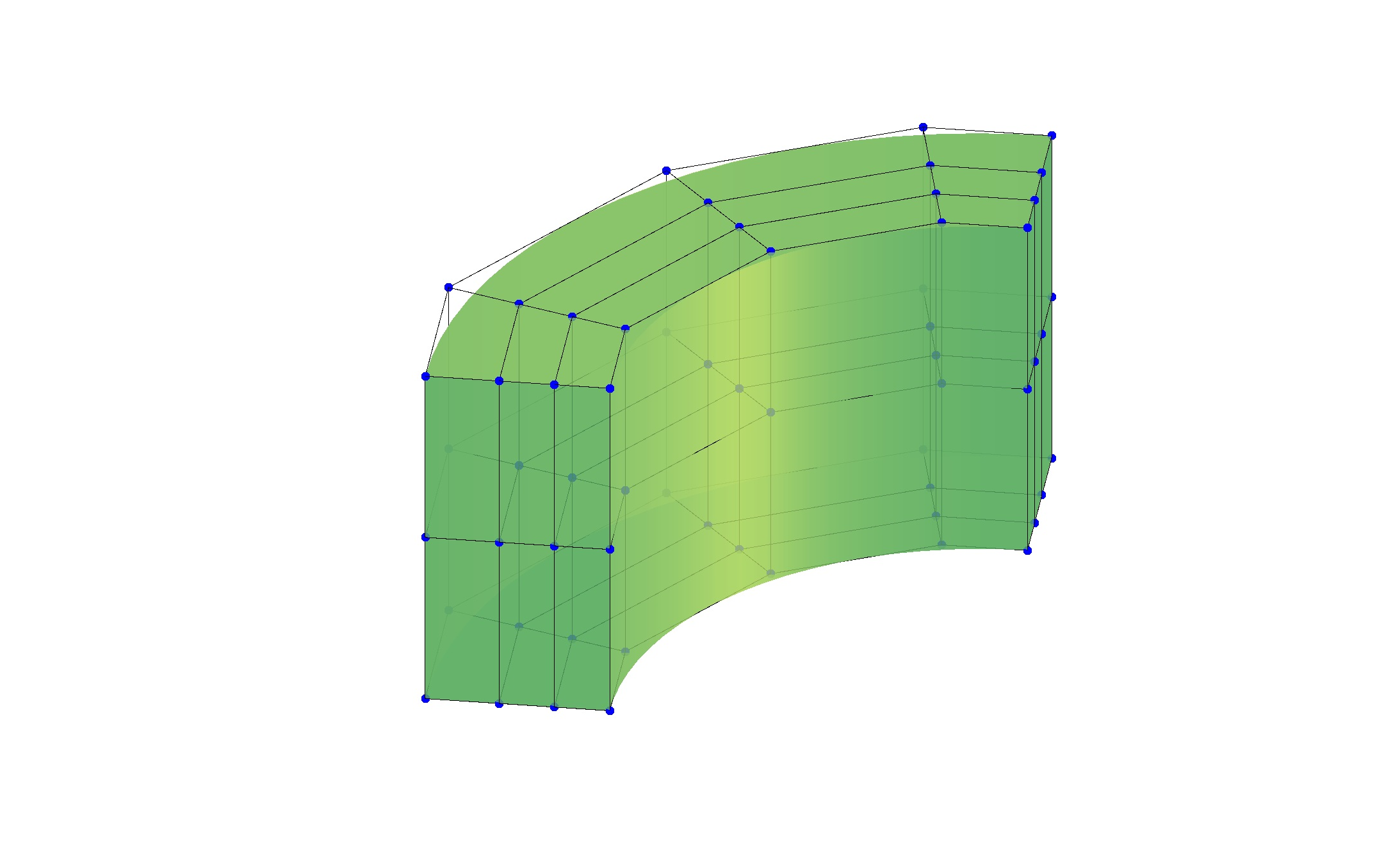}
			\caption{The parametrized domain $\Omega$ (in green) is a NURBS mapping defined on the control mesh (black edges) with the corresponding control points (blue dots).}\label{fig:control_mesh}
		\end{figure}

B-spline basis functions of degree $p$ are defined based on an ordered knot vector $\Xi = \{\xi_1, \ldots, \xi_{n+p+1}\}$, with $0 \le \xi_i \le \xi_{i+1} \le 1$ for every $i$. Throughout this work, we consider open knot vectors, meaning that the first and last knot occur with multiplicity $p+1$. Applying the Cox-de Boor formula \cite[Chapter IX]{de-Boor_2001aa}, the $i$-th basis function in the reference domain $(0,1)$, for $i=1, \ldots, n$, can be computed and we denote by $S_p(\Xi)$ the space they span. Multivariate spaces in the reference domain $\hat{\Omega} = (0,1)^3$ are defined by a tensor-product of univariate B-splines. Given a degree $p_j$ and a knot vector $\Xi_j$ associated with the $j$-th parametric direction, for $j=1, 2,3$, the multivariate basis functions are defined as
		$$
		\hat B_{\mathbf{i}}^{\mathbf{p}} (\boldsymbol{\xi}) = \prod_{j=1}^{3} \hat B_{i_j}^{p_j}(\xi_j),
	    $$
		where $\mathbf{p} = (p_1, p_2, p_3)$ is the vector of polynomial degree and $\mathbf{i} = (i_1, i_2,i_3)$ the multivariate index. They form a basis of the multivariate spline space $S_{p_1,p_2,p_3}(\Xi_1,\Xi_2,\Xi_3) = S_{p_1}(\Xi_1) \otimes S_{p_2}(\Xi_2) \otimes S_{p_3}(\Xi_3)$. 
        By assigning a control point $\mathbf{P}_{\mathbf{i}} \in \mathbb{R}^3$ to each basis function
        \begin{equation} \label{eq:param}
			\mathbf{F}(\boldsymbol{\xi}) = \sum_{\mathbf{i}} {\mathbf{P}}_{\mathbf{i}} \hat B_{\mathbf{i}}^{\mathbf{p}} (\boldsymbol{\xi}), \quad \boldsymbol{\xi} \in \hat{V},
		\end{equation}
        flexible spline geometries are built as a map from the reference domain $\hat{\Omega}$ to the physical domain $\Omega \subset \mathbb{R}^3$. The weights in \acp{NURBS} basis functions provide additional control over the geometry when these functions replace the B-spline basis functions in \eqref{eq:param}~\cite[Chapter~2]{Hughes_2005aa}. \acp{NURBS} can represent many curved geometries exactly, including all conic sections~\cite{Hughes_2005aa}. The control mesh is defined as the structured grid of hexahedral trilinear elements given by the set of control points in \eqref{eq:param}. An example of a parametrized domain with its corresponding control mesh is depicted in \autoref{fig:control_mesh}.
Let the domain $\Omega \subset \mathbb{R}^3$ be defined through a trivariate NURBS mapping, that is a bi-Lipschitz homeomorphism, which prevents geometric singularities, see \cite[Section~3]{Beirao-da-Veiga_2014aa}. We also assume, for simplicity, that the degrees are equal in all directions, that is, $p_j = p$ for every $j$. Removing the first and last knot from the knot vector $\Xi$ gives the modified knot vector $\Xi'$ and the spline space $S_{p-1}(\Xi')$ of degree $p-1$. 
Following~\cite{Buffa_2010aa,Buffa_2011aa}, we define a discrete de Rham diagram of spline spaces as
	\begin{equation}
		\begin{tikzcd}
			S_p^0(\Omega) \arrow[r,"\nabla"] & S_p^1(\Omega) \arrow[r,"\nabla \times"] & S_p^2(\Omega) \arrow[r,"\nabla \cdot"] & S_p^3(\Omega),
		\end{tikzcd}
		\label{eq:spline_derham}
	\end{equation}
	where the spaces are obtained by combining splines of degrees $p$ and $p-1$. In particular, the curl-conforming space is given by
	\begin{align*}
		& S_p^1(\Omega) = \{ \mathbf{u} \in \Hcurl : \mathbf{u} \circ \mathbf{F} = (D \mathbf{F}^\top)^{-1} \hat {\mathbf{u}}, \, \hat {\mathbf{u}} \in S_p^1(\hat \Omega) \}, \\
		& S_p^1(\hat \Omega) = S_{p-1,p,p}(\Xi'_1,\Xi_2,\Xi_3) \times S_{p,p-1,p}(\Xi_1,\Xi'_2,\Xi_3) \times S_{p,p,p-1}(\Xi_1,\Xi_2,\Xi'_3),
	\end{align*}
	where $D\mathbf{F}$ is the Jacobian of the parametrisation.
The geometry mapping $\mathbf{F}$ associates each basis function of $S_p^0(V)$ with a control point, that is, a vertex of the control mesh. In the same way, each basis function of $S_p^1(V)$ is associated with an edge of the control mesh, as for the classical Nédélec edge elements \cite{Kapidani_2022aa}. Homogeneous Dirichlet boundary conditions are imposed by simply removing the degrees of freedom corresponding to boundary entities. More precisely, boundary control points are not excluded in $S_p^0(\Omega) \cap \Hograd$, whereas boundary edges are not considered for $S_p^1(\Omega) \cap \Hocurl$.
These properties are formalized by a family of isomorphisms between the spline spaces and the corresponding low-order finite element spaces on the control mesh. The isomorphisms commute with the differential operators. For details, see \cite{Back_2011aa} and \cite[Chapter 5]{Beirao-da-Veiga_2014aa}. Such commutative isomorphisms are fundamental for extending the discrete tree-cotree gauge to the \ac{IGA} framework and for constructing generators of the cohomology groups~\cite{Kapidani_2022aa, Kapidani_2024aa}.

\subsection{Spline complex on multi-patch domains}
\label{sec:IGA_mp}
Note that the use of a single map from the reference to the physical domain as in \eqref{eq:param} works only for simple geometries which are the image of a single cube, a so called patch. For most practical applications, the geometry is therefore described by a multi-patch parametrization $\overline \Omega = \bigcup_{j=1}^N \overline{\Omega^{(j)}}$ where each subdomain is obtained from a mapping $\mathbf{F}^{(j)} : (0,1)^3 \rightarrow \Omega^{(j)}$. We assume that on the interfaces the mappings and the knot vectors coincide  up to an affine transformation and that the basis functions of the two adjacent patches correspond one-to-one. For more details on the conforming discretization, see \cite{Kleiss_2012ab} and \cite[Assumption~3.5]{Beirao-da-Veiga_2014aa}.

The multi-patch spline spaces are obtained by combining the corresponding spline spaces defined on each patch, denoted by $S_p^k(V^{(j)})$ for $k=0, \ldots, 3$, and enforcing the required continuity across interfaces:
\begin{align*}
	& S_p^0(\Omega) = \{ u \in H^1(\Omega) : u|_{\Omega^{(j)}} \in S_p^0(\Omega^{(j)}) \}, \\
	& S_p^1(\Omega) = \{ \mathbf{u} \in \mathbf{H}(\mathbf{curl}, \Omega): \mathbf{u}|_{\Omega^{(j)}} \in S_p^1(\Omega^{(j)}) \}, \\
	& S_p^2(\Omega) = \{ \mathbf{u} \in \mathbf{H}(\mathrm{div}, \Omega): \mathbf{u}|_{\Omega^{(j)}} \in S_p^2(\Omega^{(j)}) \}, \\
	& S_p^3(\Omega) = \{ u \in L^2(\Omega) : u|_{\Omega^{(j)}} \in S_p^3(\Omega^{(j)}) \}.
\end{align*}
In practice, this is done with the help of the control mesh: matching control points, edges and faces on neighboring patches are identified and merged, in the same way that local degrees of freedom are assembled in finite elements. The process is called glueing \cite{Vazquez_2016aa}. For the vector-valued spaces $S_p^1(\Omega)$ and $S_p^2(\Omega)$, the orientation of the basis functions must be handled consistently across interfaces. Because the control points match at patch interfaces, the individual control meshes can be combined into a global control mesh. This allows us to extend the single-patch construction to the multi-patch case by defining lowest-order finite element spaces on the global mesh and establishing commutative isomorphisms with the corresponding spline spaces.

\subsection{Discrete weak formulation}
\label{sec:IGA-weak}
Given the discrete spaces, we can write the variational formulation~\eqref{eq:weak_T} in its discrete form as follows. Find $\bT_h \in  S_p^1(\Omega) \cap H_0(\curl;\Om)$ such that
\begin{equation}
	\label{eq:discrete_T}
	\underbrace{\int_{\Om} \rho\,\curl\bT_h \cdot \overline{\curl \bT'_h} \,\mathrm{d}\Omega}_{\mathbf{R}}
	+ \i\omega \underbrace{\int_{\Om}\mathcal{G}(\curl\bT_h) \cdot \overline{\curl\bT'_h}\,\mathrm{d}\Omega}_{\mathbf{L}}
	= -\i\omega \underbrace{\int_{\Om} \bA_\mathrm{s} \cdot \overline{\curl\bT'_h} \,\mathrm{d}\Omega}_{\mathbf{a}_\mathrm{s}}
\end{equation}
for all $\bT'_h  \in  S_p^1(\Omega) \cap H_0(\curl;\Om)$. This can be written as the linear system
\begin{equation}
    \label{eq:linear_systemT}
	\left(\mathbf{R} + \i\omega\mathbf{L}\right)\mathbf{t} = -\i\omega\mathbf{a}_\mathrm{s},
\end{equation}
where $\mathbf{t}$ is the vector of unknowns and $\mathbf{Z}= \mathbf{R}+\i \omega\mathbf{L}$ is the dense system matrix. In particular, $\mathbf{R}$ is a sparse matrix as known from differential \ac{FEM}, while $\mathbf{L}$ is a dense matrix. The next chapter discusses the implications of higher-order discretization for the assembly, the solving and convergence of the method.
 
\section{Higher-order volume integral method}
\label{sec:IGAVIM}
This section introduces an isogeometric volume integral method for eddy current problems. In particular, it discusses the problems and advantages that arise when going from a low-order to a higher-order discretization. We first justify the choice of the $\bT$-formulation, then describe tree-cotree gauging and the computation of the cohomology. Next, we present the method to evaluate the singular integrals. We then show well-posedness and derive the expected convergence rates. Finally, we give implementation details.
\subsection{Choice of formulation}
\label{sec:formulation}
Three formulations are available for the solenoidal constraint: the mixed $\bJ$-$\varphi$-formulation, the $\bJ$ formulation with a divergence-free discretization by \ac{MCA}, and the $\bT$ formulation~\cite{Albanese_1988aa}.
In low-order \ac{VIM} codes, the $\bJ$-formulation is the more popular choice because the solenoidal constraint can be enforced by \ac{MCA} on the circuit analogue for all topologies~\cite{Passarotto_2022aa,Nguyen_2012ab}. For higher-order discretizations, the situation changes. The circuit interpretation assumes a uniform current within each element, and to our knowledge no circuit equivalent has been identified yet for higher-order bases. \ac{MCA} is therefore not available. This leaves the $\bJ$-$\varphi$- and the $\bT$-formulation. The $\bJ$-$\varphi$-formulation enforces current conservation explicitly. It needs no cohomology generators and handles simply and multiply connected domains alike, but it has more unknowns and leads to a saddle-point system~\cite{Lucchini_2021aa}. In constrast, the $\bT$-formulation has fewer unknowns and no saddle-point structure. Its drawbacks are the gauge freedom of the potential, which tree-cotree gauging can remove, and, for multiply connected conductors, the need to compute the first cohomology generators~\cite{Lucchini_2021aa}. Since this a preprocessing step, for which methods of linear complexity in most cases exist~\cite{Dlotko_2017aa} and which are applicable to isogeometric discretizations~\cite{Kapidani_2024aa}, we use the $\bT$-formulation in this work.
\subsection{Tree-cotree gauging}
\label{sec:tree_cotree}
The system matrix $\mathbf{Z}$ from the linear system resulting from the discrete weak form of the $\bT$-formulation \eqref{eq:discrete_T} is singular. This is rooted in the lack of uniqueness of the current vector potential $\mathbf{T}$ due to the null space of the curl operator. A consistent way to remove the null-space is tree-cotree gauging, originally proposed by Albanese and Rubinacci in \cite{Albanese_1988aa} for exactly this formulation and used later also for differential formulations, see \cite{Bossavit_1998aa,Munteanu_2002aa}. Kapidani et al. extended it to spline spaces in \cite{Kapidani_2022aa}. They make use of the fact that in spline spaces we can associate the \acp{DoF} with edges in the control grid, which was introduced in the previous section. For completeness, we first introduce the concept in the low-order finite element case, and then transfer the idea to the general \ac{IGA} setting. For details, the interested reader is referred to~\cite{Kapidani_2022aa}.

In the low-order edge element space, \acp{DoF} can be physically interpreted as line integrals of vector fields over the edges in the mesh \cite{Nedelec_1980aa}. By constructing a spanning tree on the mesh graph, we can find a set of edges that connect each node, the tree edges ($T$). We denote the complementary set of edges as the cotree ($C$). 
It was shown in \cite{Albanese_1988aa} that by partitioning \eqref{eq:linear_systemT} into the block system
\begin{equation}\label{eq:decomposed_system}
	\begin{bmatrix}
		\mathbf{Z}_{CC} & \mathbf{Z}_{CT}\\
		\mathbf{Z}_{TC} & \mathbf{Z}_{TT}
	\end{bmatrix}
	\begin{bmatrix}
		\mathbf{t}_{C}\\
		\mathbf{t}_{T}
	\end{bmatrix} = -\i\omega
	\begin{bmatrix}
		{\mathbf{a}_\mathrm{s}}_{C}\\
		{\mathbf{a}_\mathrm{s}}_{T}
	\end{bmatrix},
\end{equation}
we can obtain a reduced system $\mathbf{Z}_{CC} \mathbf{t}_C = {\mathbf{a}_\mathrm{s}}_C$ with a unique solution. The \acp{DoF} associated with the tree can be set to zero, as only the curl of the solution is of relevance. To correctly incorporate Dirichlet boundary conditions, the construction of the tree starts from the boundary and then grows towards the interior \cite{Dular_1995aa}. Edges on $\partial\Omega$ must not be added to the cotree, even if they are not part of the grown tree, because the Dirichlet boundary condition sets their associated \acp{DoF} to zero.

\begin{figure}
	\centering
	\begin{subfigure}[t]{0.49\textwidth}
		\centering
		\includegraphics[width=\textwidth,trim=2cm 2.5cm 1cm 2cm, clip]{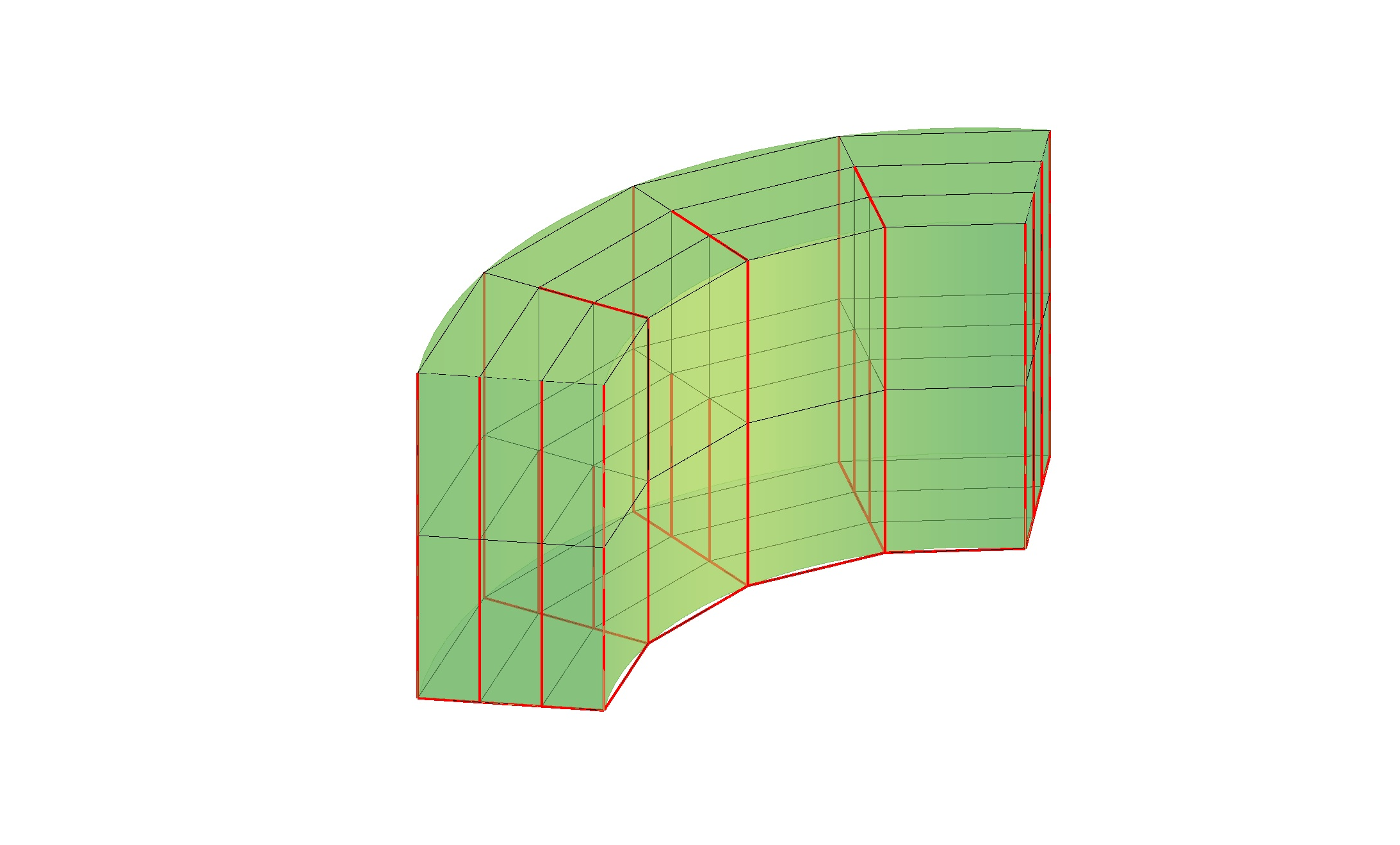}
		\caption{The spanning tree (in red) for the domain in \autoref{fig:control_mesh}.}
		\label{fig:tree_example}
	\end{subfigure}
	\hfill
	\begin{subfigure}[t]{0.49\textwidth}
		\centering
		\begin{tikzpicture}
			\node (img) at (0,0) {\includegraphics[width=\textwidth,trim=2cm 4cm 1cm 2cm, clip]{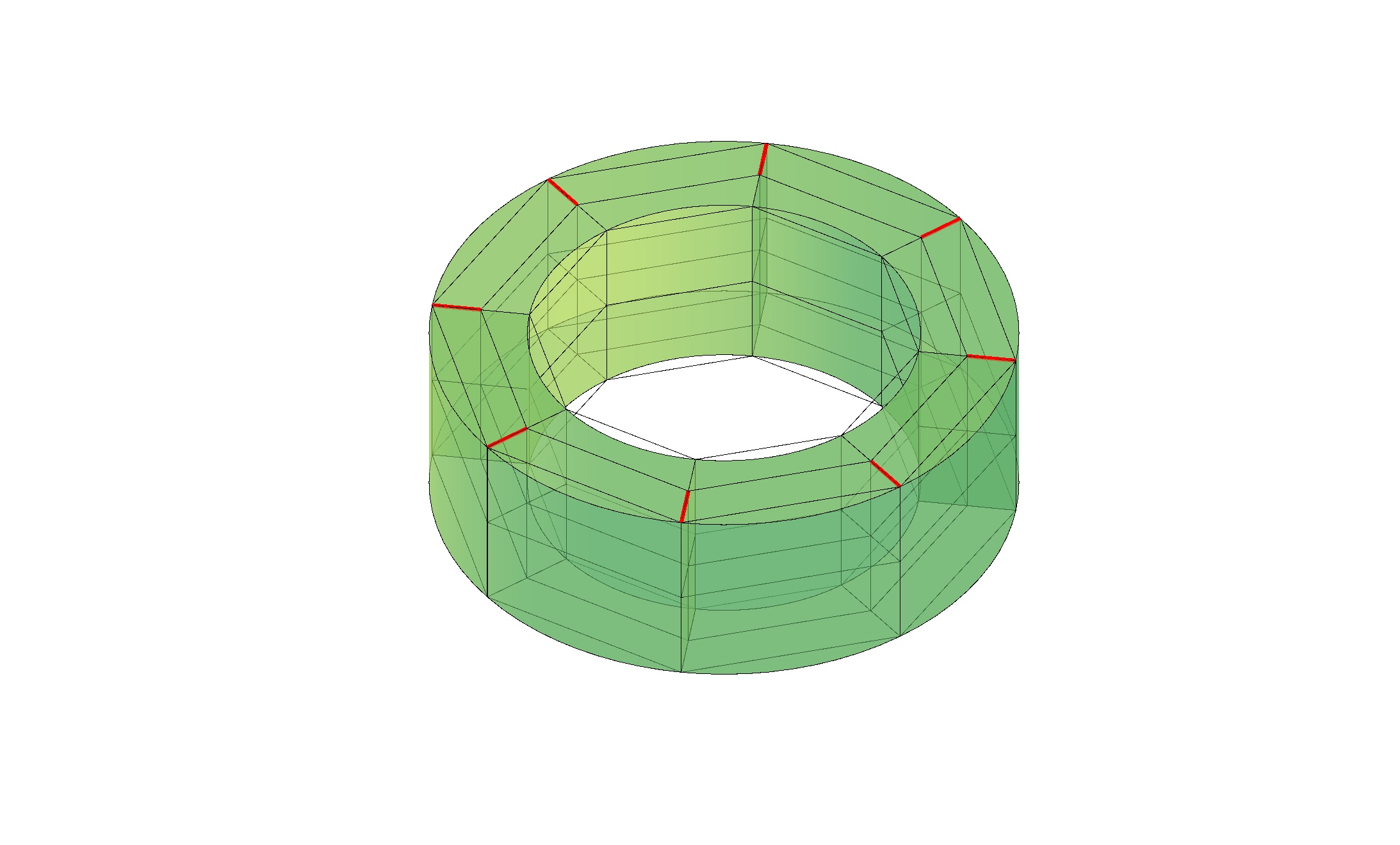}};
\draw[blue, thick, ->] (1.7,0.7) arc[start angle=20,end angle=378,x radius=1.75cm, y radius=1.1cm];
		\end{tikzpicture}
		\caption{The independent current loop (in blue) together with the associated cohomology generators (in red).}
		\label{fig:cohom_example}
	\end{subfigure}
	\caption{Topological preprocessing on the control mesh: (a) tree-cotree gauging, (b) cohomology generators for a multiply connected domain.}
	\label{fig:tree_cohom}
\end{figure}

In the isogeometric setting with $p>1$, the \acp{DoF} no longer admit the direct physical interpretation of edge line integrals. Nevertheless, through the isomorphisms to the lowest-order spaces on the control mesh described in \autoref{sec:IGA_sp}, they remain naturally associated with control mesh edges. As a consequence, the tree-cotree construction can be carried out entirely on the control mesh of the corresponding lowest-order space. The resulting tree and cotree edges are then mapped back to the associated B-spline basis functions in the high-order space. \autoref{fig:tree_example} illustrates a possible tree on the control grid of a spline geometry. This approach enables the direct reuse of existing tree-cotree implementations. In this regard, higher-order isogeometric discretizations offer a distinct advantage over higher-order finite elements, for which tree-cotree gauging typically requires the construction of suitable basis functions; see, e.g., \cite{Alonso-Rodriguez_2020aa,Schoberl_2005aa}. Once the tree-cotree gauge has been imposed, the reduced system, containing only cotree \acp{DoF}, has a unique solution and can be solved either directly or iteratively. This yields the correct solution for simply connected domains. However, multiply connected domains require additional global unknowns detected by cohomology computation~\cite{Bettini_2017aa}.

\subsection{Cohomology computation for multiply connected regions}
\label{sec:multiply}
Enforcing the solenoidal constraint by introducing a current vector potential is sufficient only if $\Omega$ is simply connected. When operating on multiply connected regions, additional loops that carry divergence-free currents need to be included as additional unknowns to restore well-posedness~\cite{Bettini_2017aa}. They can be accounted for by computing the first cohomology group of $H^1(\partial\Omega)$~\cite{Bossavit_1998aa, Voltolina_2021aa}. The idea is illustrated in~\autoref{fig:cohom_example}, where the independent current loop is drawn in blue and the corresponding edges forming the cohomology group in red.
Following~\cite{Voltolina_2021aa}, all solenoidal currents $\mathbf{I}$ can be spanned by
\begin{equation}
    \label{eq:current_multiply}
	\mathbf{I} = \operatorname{curl} \left(\bt + \mathbb{H}\mathbf{i}\right)
\end{equation}
where the \acp{DoF} array $\bt$ is the current vector potential and $\mathbb{H}$ stores a set of representatives of the first cohomology group generators $H^1(\partial\Omega)$. The number of independent current loops $\mathbf{i}$ equals the 1st Betti number, which is the number of 1-dimensional holes in $\Omega$. Inserting \eqref{eq:current_multiply} into \eqref{eq:linear_systemT} and pre-multiplying by $\begin{bmatrix}\mathbb{1} & \mathbb{H}\end{bmatrix}^\top$, where $\mathbb{1}$ is the identity matrix of correct size, yields the resulting discrete system 
\begin{equation}
 \begin{bmatrix}
	\mathbf{Z} & \mathbf{Z}\mathbb{H}\\
    \mathbb{H}^\top \mathbf{Z} & \mathbb{H}^\top\mathbf{Z}\mathbb{H}
 \end{bmatrix}
\begin{bmatrix}
    \bt\\
    \mathbf{i}
\end{bmatrix} = -\i\omega
\begin{bmatrix}
    \mathbf{a}_\mathrm{s}\\
    \mathbb{H}^\top \mathbf{a}_\mathrm{s}
\end{bmatrix}.
\end{equation}
We use Topoprocessor, an open-source implementation to compute $\mathbb{H}$ from \cite{Dlotko_2017aa}. For higher-order finite element discretizations, cohomology generators can typically be retained from the corresponding lowest-order edge element space, and the use of hierarchical bases considerably simplifies their computation \cite{Khebir_2018aa}. In contrast, \ac{IGA} does not provide a hierarchical basis. Nevertheless, the control mesh can again be exploited, similarly to the tree-cotree construction discussed above. The main ideas were presented in~\cite{Kapidani_2024aa} for mixed differential formulations of eddy current problems and will be applied to the integral approach here.
The objective is to compute the set of representatives $\mathbb{H}$ of the first cohomology group generators $H^1(\partial \Omega)$. The commuting isomorphisms between the spline de Rham complex and the corresponding lowest-order finite element complex on the control mesh preserve the underlying cohomological structure~\cite{Kapidani_2024aa}. Consequently, cohomology generators can be computed entirely on the hexahedral control mesh using standard graph-based algorithms originally developed for lowest-order discretizations and then mapped to the spline space through the inverse isomorphisms~(see~\autoref{fig:cohom_example}). This approach reduces the problem to combinatorial operations on the control mesh. Similar to tree-cotree techniques, the construction exploits spanning-tree structures and graph locality, which avoids dense algebraic procedures. According to~\cite{Dlotko_2010aa,Kapidani_2024aa}, the complexity is at most linear in the number of degrees of freedom, except in rare pathological cases. The resulting generators have localized support and sparse representations. We refer to \cite{Kapidani_2024aa} for the algorithmic details and numerical validation. 
\subsection{Singular integrals}
\label{sec:integrals}
Assembling the dense imaginary part $\mathbf{L}$ of the system matrix $\mathbf{Z}$ requires evaluating the double volume integral 
\begin{equation}
    \mathbf{L} 
    = j\omega\int_{\Om}\mathcal{G}(\curl\bT_h) \cdot \overline{\curl\bT_h'}\,\mathrm{d}\Omega 
    = j\omega \mu_0 \int_{\Om}\int_{\Om} k(\bx, \by) \, \curl\bT_h(\by) \cdot \overline{\curl\bT_h'(\bx)}
    \,\mathrm{d}\Om(\by)\,\mathrm{d}\Om(\bx),\label{eq:singular_stiffness_matrix_full_form}
\end{equation}
whose integral evaluation is improper for adjacent elements because the kernel~\eqref{eq:biotsavart} has a singularity of order one at $\bx=\by$ \cite{Herschlein_2002aa}. Therefore, the quadrature needs to be treated with extra care.
Semi-analytical solutions for low order discretizations based on singularity extraction exist and can be for example found in~\cite{Fabbri_2008aa,Fabbri_2009aa}. However, the computation of the six-dimensional integrals with high order basis functions of arbitrary degree requires for numerical integral evaluation techniques. One common strategy consists in approximating the integral by choosing two different quadrature rules for two adjacent or coinciding integration domains $\Omega(\bx)$ and $\Om(\by)$ respectively~\cite{Passarotto_2022aa}. We will refer to it as \ac{GPS} technique. In particular, we will use the Gauss-Legendre rule with $n_x = n$ and $n_y = n + 1$ with quadrature degree $n\in \mathbb{N}$. This choice is supposed to prevent the quadrature points of $\Om(\bx)$ and $\Om(\by)$ from coinciding. The Euclidean distance should then never vanish, which avoids a division by zero. We will show in \autoref{sec:quadrature_results} that this method is diverging for increasing quadrature degrees due to floating-point arithmetic. Therefore, we turn to transformation-based approaches~\cite[Section 4.14]{Squire_1970aa}. 

As in~\cite{Dolz_2019ae} for IGA-based boundary element methods, we propose to apply a coordinate-transformation based regularization technique based on the idea of Michael G. Duffy, presented in~\cite{Duffy_1982aa}. Duffy demonstrated how singular integrals over square-based pyramids or cubes preserving a singularity in a single vertex can be regularized by means of a simplex-transformation, isolating the singular behavior within a single coordinate which then finally cancels with the Jacobian of the respective coordinate transform. The extension to singularities, covering arbitrary dimensional subspaces of $\Om(\bx) \cap \Om(\by)$ for arbitrary dimensional integration domains that can be represented as a union of non-overlapping parallelotopes is presented in~\cite{Chernov_2010aa}. Since each patch in the considered isogeometric setting is a non-overlapping composition of hexahedral trilinear elements, our approach follows \cite{Chernov_2010aa} for three-dimensional parallelotopes. Thus, the examined singularity subspaces may either cover a common node, a common edge, a common surface of two neighbored cuboids or a full cuboid, if integral \eqref{eq:singular_stiffness_matrix_full_form} is evaluated over the same mesh element for both integration variables $\bx$ and $\by$. A crucial step in the implementation consists in the correct identification of the particular neighborhood relationship between two elements. This preprocessing step uses the canonical index scheme, uniquely identifying the exact position of each mesh element. Following the example in~\cite{Chernov_2013aa}, we apply a Gauss-Jacobi quadrature rule to the singular variable, whose modified quadrature weights incorporate both the dimension of the singularity support $\Om(\bx)\cap \Om(\by)$ as well as the order of the singularity itself. We use a Gauss-Legendre quadrature rule for the remaining five non-singular variables. The applied quadrature degree $n$ is equal to $p+1$ for each of the six coordinates of the double volume integral, where $p$ is the polynomial degree of the B-spline basis functions. We use the same quadrature degree for each parametric direction within a single integration domain. If two mesh elements do not touch, we use standard Gauss-Legendre quadrature of degree $n$ for both domains. This choice of quadrature degree is based on the numerical results in \autoref{sec:results}, which indicate that the quadrature errors are sufficiently small compared to the spatial discretization error and therefore do not limit the convergence. The same degree is applied to the computation of the $\mathbf{R}$-matrix, where no singularity occurs.

\subsection{Error estimates}
\label{sec:estimates}
Having established the well-posedness of the $\bT$-formulation in the continuous space in \autoref{sec:well-posedness}, we now analyze the discrete problem. The goal is to derive the expected convergence rates with respect to the maximum mesh size $h$ and the polynomial degree $p$. We build on the discrete spline spaces and their approximation properties of~\cite{Buffa_2019ac}.

    \begin{assumption}\label{ass:disc}
		The domain is parametrized by a multi-patch geometry with patches $\Om_i$, $i=1,\dots,N$. The parametrization is given by an invertible, non-singular parametrization $\mathbf{F}_{i, 1\leq i \leq N}$ with $\mathbf{F}_i \in C^\infty \left([0,1]^3\right)$. Let $X_h\subset H_0(\curl;\Om)$ be the $H(\curl)$-conforming isogeometric multi-patch spline space of degree $p$ as defined in \cite{Buffa_2019ac} with maximum mesh size $h$. \end{assumption}
	
If $W_h:=X_h\cap W\neq\{0\}$, the matrix associated with the sesquilinear form $a$ on $X_h$ is singular. To obtain a well-posed discrete problem, we use an orthogonally gauged space $V_h$ defined as
	\begin{equation}\label{eq:Vh}
		V_h:=\bigl\{\mathbf v_h\in X_h:\ (\mathbf v_h,\mathbf w_h)_{L^2(\Om)^3}=0\ \ \forall\,\mathbf w_h\in W_h\bigr\},
	\end{equation}
	which is a discrete Coulomb gauge.
	Since $W_h$ is finite dimensional, $X_h=W_h\oplus V_h$, and the
	splitting is orthogonal in $L^2(\Om)^3$ and in $H(\curl;\Om)$ because $\curl W_h=\{0\}$.
	Consequently,
	\begin{equation}
		\curl V_h=\curl X_h
		\label{eq:curlVh}
	\end{equation} and $V_h\cap\ker\curl=\{0\}$.
    	The discrete problem is to find $\bT_h\in V_h$ such that
	\begin{equation}\label{eq:disc}
		a(\bT_h,\bS_h)=F(\bS_h) \qquad\forall\,\bS_h\in V_h.
	\end{equation}
Quadrature of the weakly singular integrals in $\G$ is not analyzed. The integrals are assumed to be evaluated exactly.
\begin{theorem}[Quasi-optimality]\label{thm:cea}
		Let $\bT\in V$ solve~\eqref{eq:weak}, and let
		$\bJ=\curl\bT$. Problem~\eqref{eq:disc} has a unique solution
		$\bT_h\in V_h$. Defining $\bJ_h:=\curl\bT_h$, we have
		\begin{align}
			\label{eq:cea}
			\|\bJ-\bJ_h\|_{L^2}
			&\le \frac{C_a}{\rho_0}
			\inf_{\bS_h\in V_h}
			\|\curl(\bT-\bS_h)\|_{L^2}.
		\end{align}
		The constants are independent of $h$.
	\end{theorem}
	\begin{pf}
		Let $\mathbf{v}_h\in V_h$ satisfy
		$a(\mathbf{v}_h,\bS_h)=0$ for all $\bS_h\in V_h$. Then testing with $\bS_h=\mathbf{v}_h$ and using Lemma~\ref{lem:ab} gives $0=\operatorname{Re}\{a(\mathbf{v}_h,\mathbf{v}_h)\}\ge\rho_0\|\curl\mathbf{v}_h\|^2$, so
		$\curl\mathbf{v}_h=0$. Thus $\mathbf{v}_h\in V_h\cap\ker\curl=V_h\cap W_h=\{0\}$ by the orthogonal
		splitting $X_h=W_h\oplus V_h$. Hence~\eqref{eq:disc} is a square linear system on
		the finite-dimensional space $V_h$ whose homogeneous problem has only the trivial
		solution, so $\bT_h$ exists and is unique. Since $V_h\subset X_h\subset H_0(\curl;\Om)$,
		\eqref{eq:testH0} from Theorem \ref{thm:wp} gives $a(\bT,\bS_h)=F(\bS_h)$ for all $\bS_h\in V_h$.
		Subtracting~\eqref{eq:disc},
		$$
		a(\bT-\bT_h,\bS_h)=0\qquad\forall\,\bS_h\in V_h .
		$$
		Defining $\be=\bT-\bT_h$ and extending the second argument by zero gives
		$$
		a(\be,\be)=a(\be,\bT-\bS_h)+a(\be,\bS_h-\bT_h).
		$$
		The last term vanishes by Galerkin orthogonality, because
		$\left(\bS_h-\bT_h\right)\in V_h$. Therefore, with Lemma~\ref{lem:ab},
		$$
		\rho_0\|\curl (\be)\|^2\le\operatorname{Re}\{a(\be,\be)\}=\operatorname{Re}\{a(\be,\bT-\bS_h)\}
		\le C_a\|\curl(\be)\|\,\|\curl(\bT-\bS_h)\| .
		$$
		Dividing by $\|\curl(\be)\|$ (the claim is trivial if it vanishes) gives
		$\|\curl(\be)\|\le(C_a/\rho_0)\|\curl(\bT-\bS_h)\|$ for every $\bS_h\in V_h$, and
		taking the infimum over $\bS_h$ proves the estimate.
	\end{pf}
Making use of the multipatch approximation result of \cite[Appendix~A]{Buffa_2019ac}, we obtain the following approximation estimate. For \(s\geq 0\), we use
	\begin{equation}
		H^s(\curl;\Omega)
		:=
		\{\mathbf{v}\in H^s(\Omega)^3:
		\curl\mathbf{v}\in H^s(\Omega)^3\}.
	\end{equation}
\begin{proposition}[Approximation of the curl]
		\label{cor:approx}
		Assume that the solution $\bT\in V$ of~\eqref{eq:weak} satisfies
		$$
		\bT|_{\Om_i}\in H^s(\curl;\Om_i),
		\qquad i=1,\dots,N,
		$$
		for an integer $2< s\le p$. Under Assumptions~\ref{ass:basic} and~\ref{ass:disc}, there exists a constant $C>0$, independent of $h$, such that
		\begin{equation}
		\inf_{\bS_h\in V_h}
		\|\curl(\bT-\bS_h)\|_{L^2}
		\le
		C h^s
		\Bigl(\sum_{i=1}^N
		\|\bT\|^2_{H^s(\curl;\Om_i)}
		\Bigr)^{1/2}.
		\end{equation}
	\end{proposition}
\begin{pf}
		Let $\widetilde\Pi\bT\in X_h$ be the multipatch quasi-interpolant of~\cite[App.~A]{Buffa_2019ac}. The approximation estimate of~\cite[Corollary~5]{Buffa_2019ac} gives
		$$
		\|\bT-\widetilde\Pi\bT\|_{H(\curl;\mathcal T_h)}
		\le
		C h^s
		\Bigl(\sum_{i=1}^N
		\|\bT\|^2_{H^s(\curl;\Om_i)}
		\Bigr)^{1/2}.
		$$
		where the broken norm is taken patchwise. By~\eqref{eq:curlVh} there exists $\bS_h\in V_h$ such that $\curl\bS_h=\curl\widetilde\Pi\bT$.
		Consequently, $$\|\curl(\bT-\bS_h)\|_{L^2}=\|\curl(\bT-\widetilde\Pi\bT)\|_{L^2}\le\|\bT-\widetilde\Pi\bT\|_{H(\curl)}.$$ 	The asserted estimate follows.
	\end{pf}For implementation, we use tree-cotree gauging \cite{Manges_1995aa,Kapidani_2022aa,Rapetti_2022aa}, which selects a complement $X_h^{\mathrm g}$ of $W_h$ in $X_h$. Thus,
	\begin{equation}\label{eq:curlXg}
		\curl X_h^{\mathrm g}=\curl X_h.
	\end{equation}
	Although $X_h^{\mathrm g}$ need not to coincide with $V_h$, the $\curl$-operator is injective in $X_h^{\mathrm g}$. Hence, by Lemma~\ref{lem:ab},
	there is a unique $\bT_h^{\mathrm g}\in X_h^{\mathrm g}$ such that 
    $$
	a(\bT_h^{\mathrm g},\bS)=F(\bS_h)
	\qquad\forall\,\bS_h\in X_h^{\mathrm g}.
	$$
	The following lemma shows that the tree-cotree gauge changes only the representative of the potential, while the discrete current coincides with the one obtained from the orthogonally gauged space.
	\begin{lemma}
    \label{lem:gauge}
    It holds that 
		$\curl\bT_h^{\mathrm g}=\curl\bT_h := \bJ_h$.
	\end{lemma}
	\begin{pf}
    The sesquilinear form $a$ and the functional $F$ depend on the test function only through its curl. Let $\bS\in V_h$.
		By~\eqref{eq:curlVh} and~\eqref{eq:curlXg} there is $\bS_h'\in X_h^{\mathrm g}$
		with $\curl\bS_h'=\curl\bS_h$, so
		$a(\bT_h^{\mathrm g},\bS_h)=a(\bT_h^{\mathrm g},\bS_h')=F(\bS_h')=F(\bS_h)$.
		Since $\curl\bT_h^{\mathrm g}\in\curl X_h=\curl V_h$, there is $\mathbf R\in V_h$ with
		$\curl\mathbf R=\curl\bT_h^{\mathrm g}$, and then $a(\mathbf R,\bS_h)=F(\bS_h)$ for all $\bS_h\in V_h$.
		Uniqueness in~\eqref{eq:disc} gives $\mathbf R=\bT_h$, proving the result.
	\end{pf}
By Lemma~\ref{lem:gauge}, the current estimate \eqref{eq:cea} also holds for the tree--cotree solution.
	\begin{corollary}[$h$-convergence]\label{cor:convergence}
		Assume that the solution $\bT\in V$ of~\eqref{eq:weak} satisfies
		$$
		\bT|_{\Om_i}\in H^s(\curl;\Om_i),
		\qquad i=1,\dots,N,
		$$
		for an integer $2< s\le p$. Under Assumptions \ref{ass:basic} and \ref{ass:disc} it holds that
		$$
		\|\curl(\bT-\bT_h^{\mathrm g})\|_{L^2}
		\le
		C h^s
		\Bigl(\sum_{i=1}^N
		\|\bT\|^2_{H^s(\curl;\Om_i)}
		\Bigr)^{1/2}.
		$$ for $\bT_h\in V_h$.
	\end{corollary}
	
	\begin{pf}
		With Lemma~\ref{lem:gauge}, the quasi-optimality estimate of Theorem~\ref{thm:cea} applies with the same curl error. The approximation estimate of Proposition~\ref{cor:approx} then gives the result, after absorbing $C_a/\rho_0$ into $C$.
	\end{pf}

\subsection{Implementation details}
Our Matlab implementation, publicly available in~\cite{Backmeyer_2026ac}, builds on the open-source package GeoPDEs~\cite{Vazquez_2016aa}, which provides curl-conforming spline-based function spaces for multi-patch geometries as introduced in~\autoref{sec:IGA_mp} and the routines to build sparse \ac{FEM} matrices, which we use to construct the matrix $\mathbf{R}$ in \eqref{eq:linear_systemT}. Moreover, we adapted an existing implementation of the tree-cotree gauge and the connection to the open-source C++ tool Topoprocessor~\cite{Dlotko_2017aa}, which we use for computing the cohomology generators. The following components were added for the volume integral formulation. We implemented the dense matrix $\mathbf{L}$ with its weakly singular kernel. Since every basis function interacts with every other one, the interactions are assembled for every pair of patches in a multi-patch geometry, including each patch with itself. The orientation of the basis functions between neighboring patches must be taken into account when the contributions are assigned to the entries of the system matrix. The singular integrals are treated with a Duffy transformation as presented in the previous paragraph. That required also the proper identification of neighboring elements to distinguish the type of singularity (common vertex, edge, surface or volume) in order to apply the correct transformation steps.Moreover, the topology preprocessing routines of~\cite{Kapidani_2024aa} were adapted from differential mixed formulations to the integral formulation with purely conducting domain. The procedure consists of four steps. First, we pass the control mesh to Topoprocessor to computes the edges corresponding to the independent current loops. Next, we identify the \acp{DoF} that belong to that edges and assign them the correct orientation. This takes into account both the orientation given by Topoprocessor and the orientation assigned by GeoPDEs when gluing the patches at their interfaces. Finally, a scaling maps the result from the $H^1$ basis back to the $H(\curl)$ basis. Finally, the system of linear equations is solved by a direct method. 
\section{Numerical results}
\label{sec:results}
The higher-order isogeometric volume integral method developed in the previous sections will be demonstrated on several numerical tests. First, the accurate computation of singular integrals is demonstrated on test cases. Second, the implementation is verified against a closed-form solution of an academic benchmark, a conducting sphere in a uniform sinusoidal magnetic field. We investigate the convergence rates of the $H(\curl)$-seminorm, the impact of higher-order geometry modeling as well as the accuracy of the computation of Joule losses over a frequency range. Finally, the cohomology computation is validated on the TEAM Workshop Problem 7 by comparing numerical results to measurements.
\subsection{Singularity evaluation with Duffy transformation}
\label{sec:quadrature_results}
We demonstrate the accuracy of the \ac{DT} regularization algorithm and compare the results to the alternative strategy, the \ac{GPS} approximation technique. For this purpose, we reproduce a numerical experiment, proposed in ~\cite[Section 6]{Chernov_2013aa}, i.e. we compute the singular integral
\begin{equation}
    I^{(q)} = \int_{\Om_{\bx}}\int_{\Om_{\by}}\frac{1}{\lVert\by-\bx\rVert_2^\alpha}\mathrm{d}\Om(\by) \mathrm{d}\Om(\bx).
\end{equation}
Integration domains $\Om_{\bx}:= [0,1]^3$ and $\Om_{\by}:= [0,1]^{q}\times [-1,0]^{3-q}$ as well as singularity order $\alpha := (6-q)-\delta$ with $\delta = \frac{1}{\pi}$ depend on the dimension $q \in \{0,1,2,3\}$ of the singular subspace $\Om(\bx)\cap \Om(\by)$. The error is measured as the relative error 
$$ 
\Delta I_{n}^{(q)} := \frac{\Big\lvert I_n^{(q)}-I_{\mathrm{ref}}^{(q)}\Big\rvert}{\Big\lvert I_{\mathrm{ref}}^{(q)}\Big\rvert}.
$$
in terms of the number of integral evaluations
$$
n_{\mathrm{ie}}= \left\{ 
\begin{array}{ll}
    (6-q) \cdot 2^q n^6 & \text{\ac{DT}-based regularization~\cite[cf. Equation (5.7)]{Chernov_2010aa},}\\
    n^3\cdot (n+1)^3 & \text{\ac{GPS} approximation.}
\end{array}
\right.
$$
The reference values $I_{\mathrm{ref}}^{(q)}$ can be found in \cite[Table 1]{Chernov_2013aa}.
\begin{figure}
    \centering
    \begin{tikzpicture}[scale=0.85]
	
\begin{axis}[tudalineplot,
  grid=major, height = 6cm,
  width = \linewidth,
  axis line style = {line width=2pt},
  at={(0.758in,0.481in)},
  scale only axis,
  xmode=log, 
  ymode= log,
  xmin=5, xmax=5e5,
  ymin=1e-9, ymax=1e4,
  axis x line=bottom,
  axis y line=left,
  tick align=outside,
  tickpos=left,
xlabel={$n_{\mathrm{ie}}$},
  ylabel={$\Delta I^{(p)}$},
  legend pos=south west,
  legend columns = 4,
  legend style = {draw=none, row sep=2.1mm},
]
\addplot[draw=TUDa-3d, mark=*,  mark options = {fill=TUDa-3d}, mark size = 1.5pt, line width= 1.5pt] table {
24	     12.3953096740879
1536      0.160746482193026
17496	  0.0118611252510767
98304     0.000390514708140444
375000    3.47314344750771e-06
};

\addplot[draw=TUDa-5d,  mark options = {fill=TUDa-5d}, mark=triangle*, mark size = 2.5pt, line width = 1.5pt] table {
16	    4.10196119671743
1024    0.0233368191852055
11664   0.00467088218487533
65536   1.09395027543258e-05
250000  3.56545335478131e-07
};

\addplot[draw=TUDa-7d,  mark options = {fill=TUDa-7d}, mark=pentagon*, mark size = 2.5pt, line width = 1.5pt] table {
10	    1.11991768352109
640	    0.00131581963260885
7290	0.00144407965083415
40960	2.91525281737037e-05
156250	5.61419812861175e-08
466560	3.86554965814412e-09
};

\addplot[draw=TUDa-11d, mark options = {fill=TUDa-11d}, mark=diamond*, mark size = 2.5pt, line width = 1.5pt] table {
6	     0.273849090101438
384	     0.000384120590262549
4374	 0.000371691468020241
24576	 1.13183854247856e-05
93750	 3.50753212585708e-08
279936	 3.27541554989708e-09
};
\addplot[dashed, draw=TUDa-3d, mark=*,  mark options = {fill=TUDa-3d}, mark size = 1.5pt, line width= 1.5pt] table {
8       28.4008855472151
216     27.9191331687665
1728    27.8448138343373
8000    27.8007123406602
27000   27.7504405118389
74088   27.7020794831641
175616  27.6578265748833
};

\addplot[dashed, draw=TUDa-5d,  mark options = {fill=TUDa-5d}, mark=triangle*, mark size = 2.5pt, line width = 1.5pt] table {
8	    8.14268612979601
216	    4.82974236028516
1728	3.31541767071530
8000	2.00057306230083
27000	0.744860365780832
74088	0.467130285283913
175616	1.64637734193856
};
\addplot[dashed, draw=TUDa-7d,  mark options = {fill=TUDa-7d}, mark=pentagon*, mark size = 2.5pt, line width = 1.5pt] table {
8	4.44733346626539
216	24.3650116986319
1728	41.4158257074145
8000	59.6987326803689
27000	79.8460310097790
74088	102.043663188856
175616	126.385036707344
};

\addplot[dashed, draw=TUDa-11d, mark options = {fill=TUDa-11d}, mark=diamond*, mark size = 2.5pt, line width = 1.5pt] table {
8	    1.27279052924390
216	    4.00202546462692
1728	8.92090557018014
8000	15.4846882531905
27000	23.9537886839330
74088	34.6005036753306
175616	47.7003481056816
};
\addlegendentry{$q^{(\mathrm{DT})}=3$};
\addlegendentry{$q^{(\mathrm{DT})}=2$};
\addlegendentry{$q^{(\mathrm{DT})}=1$};
\addlegendentry{$q^{(\mathrm{DT})}=0$};
\addlegendentry{$q^{(\mathrm{GPS})}=3$};
\addlegendentry{$q^{(\mathrm{GPS})}=2$};
\addlegendentry{$q^{(\mathrm{GPS})}=1$};
\addlegendentry{$q^{(\mathrm{GPS})}=0$};
\end{axis};
\end{tikzpicture}
     \caption{Convergence of the relative error for the academic benchmark example from~\cite{Chernov_2013aa} for the Duffy-transformation based singularity regularization approach (solid lines) and the gauss-point shift approximation method (dashed lines). Parameter $q$ gives the dimension of the singularity support of the integration over two unit cubes: $q=3$ (common volume), $q = 2$ (common surface), $q=1$ (common edge), $q = 0$ (common node).}
    \label{fig:chernov_benchmark}
\end{figure}
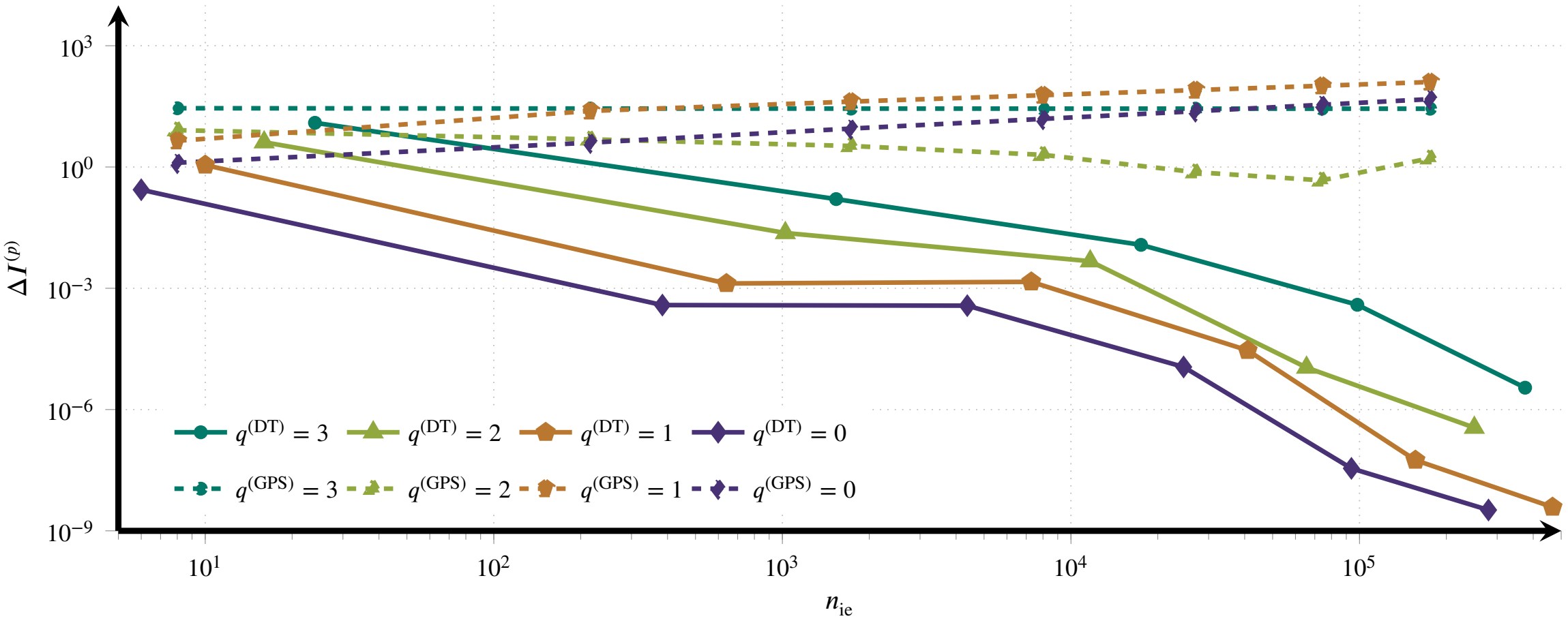
As we see in~\autoref{fig:chernov_benchmark}, the proposed \ac{DT}-based quadrature algorithm converges towards the expected reference solution in each of the four considered test scenarios. The results that were obtained with the \ac{GPS} technique show divergent behavior. As mentioned in \ref{sec:integrals}, the Euclidean distance $\delta$ between the source point $\by$ and the evaluation point $\bx$ diminishes with an increasing quadrature degree $n$. Amplified by the singularity order $\alpha$, this causes a division by almost zero for each summand of the integrand, which, in floating-point arithmetic, leads to a blow-up of the integral. The results in ~\autoref{fig:chernov_benchmark} demonstrate the need of proper singular integral regularization techniques, if reliability in the numerical results shall be preserved. 

\subsection{Conducting sphere}
We compare our implementation to a standard eddy current benchmark problem to validate the convergence rates theoretically derived in~\autoref{sec:estimates} and to investigate the properties of the new method. A solid conducting sphere of radius $R=\SI{1}{\meter}$ and conductivity $\sigma= \SI{1e7}{\siemens\per\meter}$ is exposed to a uniform sinusoidal magnetic flux density $\mathbf{B}_\mathrm{s}$ of amplitude $\mathbf{B}_{\text{s},\text{max}} = \SI{1e-3}{\tesla}$ at $f=\SI{0.125}{\hertz}$. The analytical solution for this problem exists and can be found in~\cite[Sec. 7.3.1]{Passarotto_2016aa}. The error is measured as the relative error in the $H(\curl)$ seminorm,
\begin{equation}
    \varepsilon = \frac{\lvert \bT_h - \bT \rvert_{H(\curl)}}{\lvert \bT \rvert_{H(\curl)}},
    \qquad
    \lvert \bT \rvert_{H(\curl)} = \lVert \curl \bT \rVert_{L^2(\Omega)},
    \label{eq:rel_error}
\end{equation}
where $\bT_h$ is the numerical solution and $\bT$ the analytical solution. In the convergence study shown in \autoref{fig:sphere_cvg} we can see that the error converges at the rates we derived in~\autoref{sec:estimates}. This supports the correctness of both the estimates and the implementation. In~\autoref{tbl:ndofs} we list the number of \acp{DoF} that are necessary to reach a certain prescribed accuracy. Values marked with $^\ast$ are extrapolated because the computation times are prohibitive. To achieve the same accuracy, basis functions of degree $p=3$ need only a tiny fraction of \acp{DoF} (even less than $0.2$\,\textperthousand) compared to conventional methods (linear function space). This reduction in number of \acp{DoF} is particularly relevant in the context of integral method, where matrices are dense. It clearly demonstrates the potential of higher-order methods.  \\
\begin{figure}
    \centering
    \begin{subfigure}{0.51\textwidth}
        \centering

\begin{tikzpicture}[scale=0.7]
	\begin{axis}[tudalineplot,
		height = 6cm,
		width = \linewidth,
		axis line style = {line width=2pt},
		at={(0.758in,0.481in)},
		scale only axis,
		xmode=log,
		xmin=2,
		xmax=9,
ymode=log,
		ymin=0.00015,
		ymax=0.4,
ylabel style={font=\color{white!15!black}},
		ylabel={$\varepsilon$},
		xlabel={$1/h$},
		axis background/.style={fill=white},
axis x line*=bottom,
		axis y line*=left,
		grid=major,
		legend style={at={(1.4,0.7)},anchor=south east},
		legend columns=2,
		]
		\addplot [color=TUDa-1b, mark=*, line width=1.5pt, mark size=3pt]
		table[row sep=crcr]{2	0.3834\\
        3 0.2604\\
        4	0.1963\\
        5	0.1574\\
        6	0.1313\\
        7	0.1127\\
		};
		\addlegendentry{$p=1$}
		\addplot [color=TUDa-1b, mark=none, line width= 1.5pt, dotted, mark size=3pt]
		table[row sep=crcr]{2	0.3929\\
			3	0.2619\\
			4	0.1965\\
			5	0.1572\\
			6	0.1310\\
			7	0.1123\\
		};
		\addlegendentry{$\mathcal O(h^1)$}
		\addplot [color=TUDa-9c, mark=diamond*, mark size=3pt, line width=1.5pt]
		table[row sep=crcr]{2	0.06505\\
			3	0.02679\\
			4	0.01445\\
			5	0.00909\\
			6	0.00626\\
			7	0.00458\\
			8	0.00350\\
			9	0.00276\\
		};
		\addlegendentry{$p=2$}
		\addplot [line width = 1.5pt,TUDa-9c,mark = none,dotted,mark size=3pt] 
		table[row sep=crcr]{2	0.05866\\
			3	0.02607\\
			4	0.01467\\
			5	0.00939\\
			6	0.00652\\
			7	0.00479\\
			8	0.00367\\
			9	0.00290\\
		};
		\addlegendentry{$\mathcal O(h^2)$}
		\addplot [color=TUDa-3c, line width=1.5pt,mark=square*, mark size=3pt]
		table[row sep=crcr]{2	0.01261\\
			3	0.00538\\
			4	0.00198\\
			5	0.00082\\
			6	0.00040\\
		};
		\addlegendentry{$p=3$}
		\addplot [color=TUDa-3c, line width= 1.5pt, dotted, mark=none, mark size = 3pt]  
		table[row sep=crcr]{2	0.0145771670758284\\
			3	0.00431916061506026\\
			4	0.00182214588447855\\
			5	0.000932938692853017\\
			6	0.000539895076882532\\
		};
		\addlegendentry{$\mathcal O(h^3)$}
		\addplot [color=TUDa-10b, line width=1.5pt, mark= oplus , mark size = 3pt]
		table[row sep=crcr]{2	0.00427\\
			3	0.00174\\
			4	0.00062\\
            5   0.0002\\
		};
		\addlegendentry{$p=4$}
		\addplot [color=TUDa-10b, dotted, mark=none, mark size = 3pt]
		table[row sep=crcr]{2	0.00884\\
			3	0.00175\\
			4	0.00055\\
            5   0.00023\\
		};
		\addlegendentry{$\mathcal O(h^4)$}
	\end{axis}
\end{tikzpicture}
       \caption{Error in the $H(\curl)$-seminorm error over the number of \acp{DoF}.}
        \label{fig:sphere_cvg}
    \end{subfigure}
    \hfill
    \begin{subfigure}{0.38\textwidth}
        \centering
       \begin{tabular}{@{}lrr@{}}
        \toprule
        & $\varepsilon=1\%$ & $\varepsilon=0.1\%$\\
        \midrule
        $p=1$ & $9\,709\,214^\ast$ & $8\,798\,741\,089^\ast$\\
        $p=2$ & $4\,284$ & $81\,417^\ast$\\
        $p=3$ & $1\,743$ & $6\,793$\\
        $p=4$ & $1\,847$ & $6\,113$\\
        \bottomrule
        \end{tabular}
        \vspace{1.5cm}
        \caption{Number of \acp{DoF} required to reach a prescribed error in the $H(\curl)$ seminorm. Values marked with $^\ast$ are extrapolated.}
        \label{tbl:ndofs}
    \end{subfigure}
    \caption{Convergence of the $H(\curl)$-seminorm error for spline basis functions of degree $p=1,2,3,4$ for the academic benchmark of a conducting sphere.}
    \label{fig:sphere_pair}
\end{figure}

\begin{figure}\center
    \begin{subfigure}{0.32\columnwidth}
        \centering
        \includegraphics[height=3cm, trim=12cm 4.5cm 12cm 4.5cm, clip]{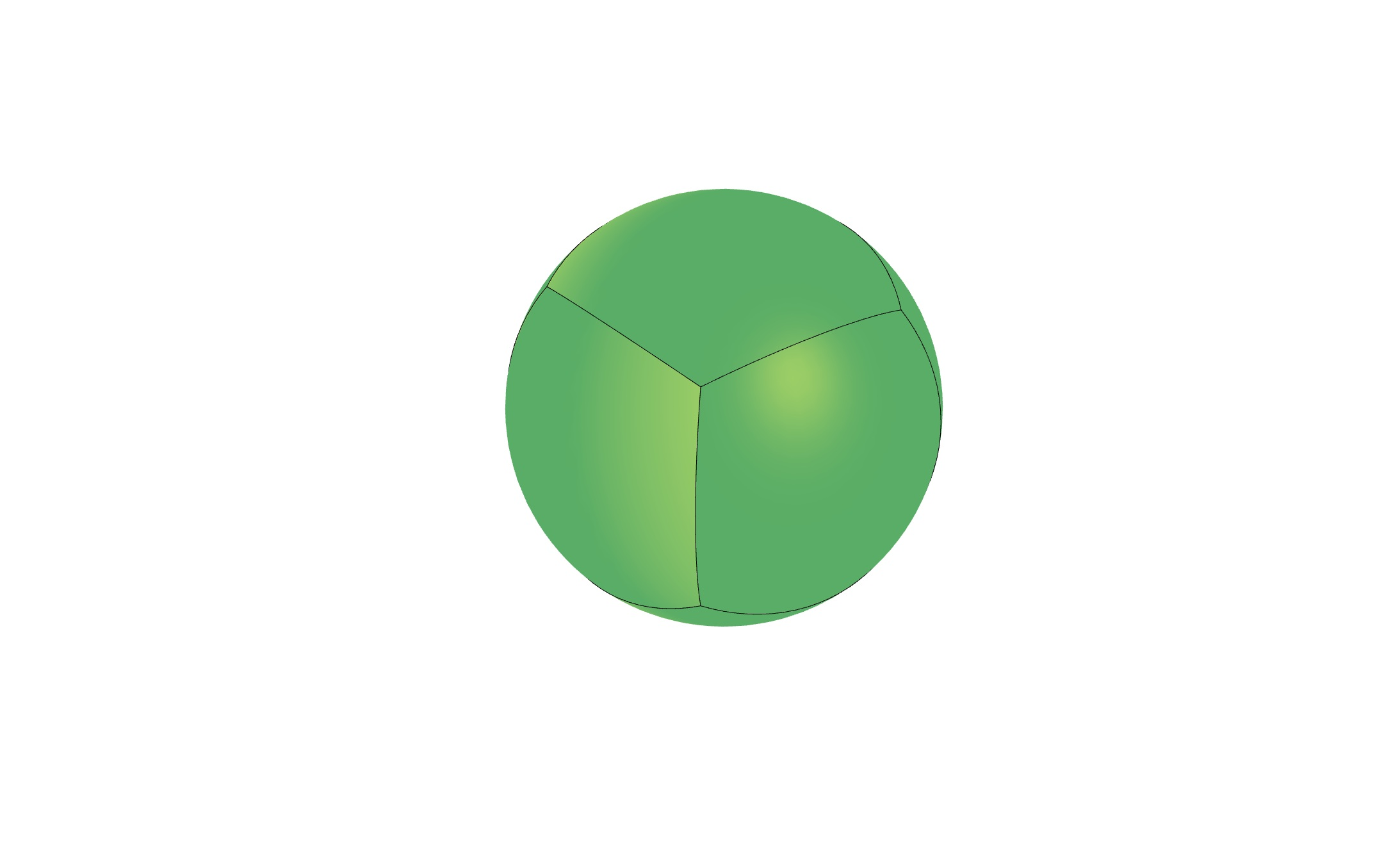}
        \subcaption{NURBS mapping (exact)}\label{fig:sphere_exact}
    \end{subfigure}
    \begin{subfigure}{0.32\columnwidth}
        \centering
        \includegraphics[height=3cm,trim=12cm 4.5cm 11.5cm 4.5cm, clip]{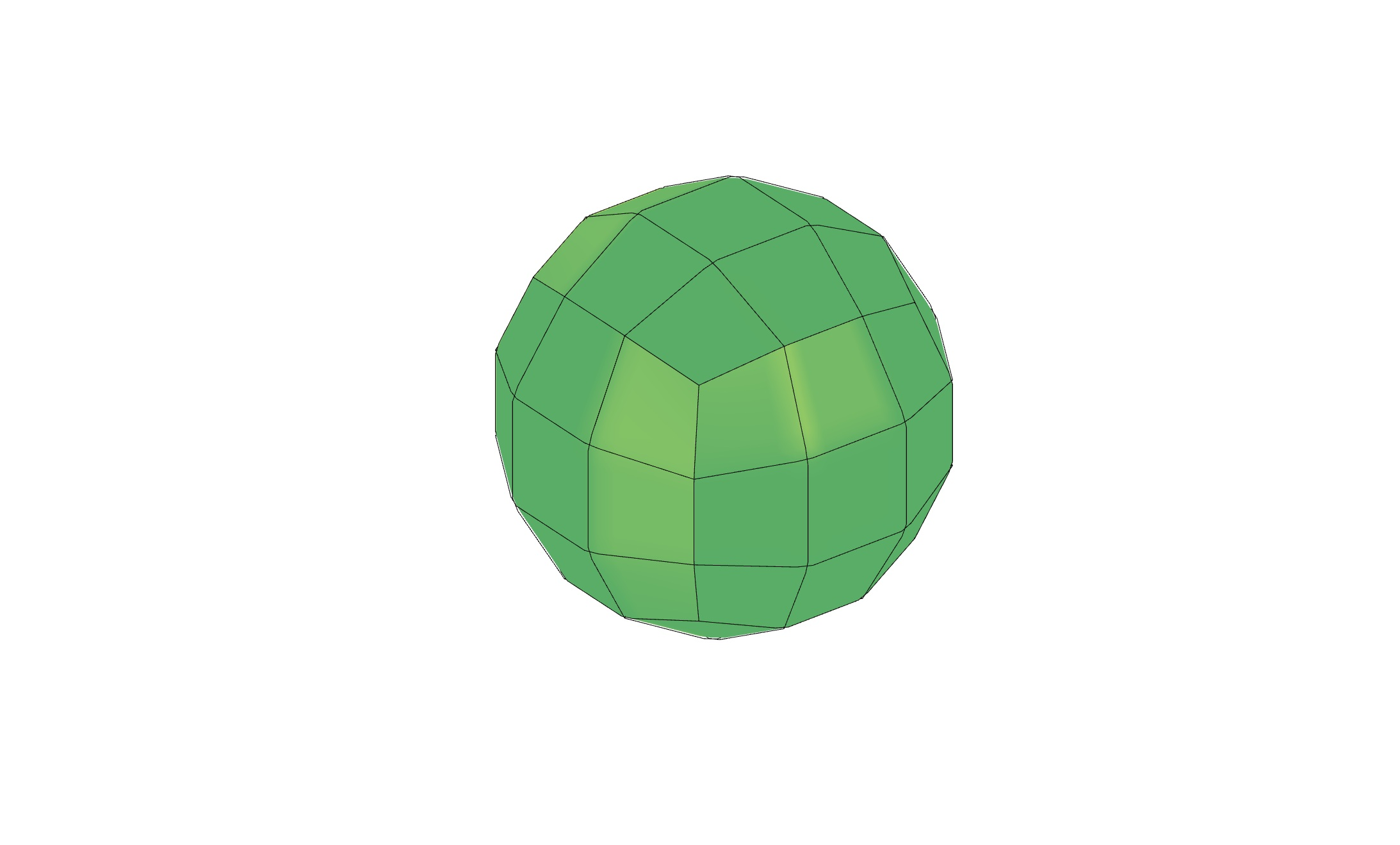}
         \subcaption{Mesh size $h$}\label{fig:sphere_approx1}
    \end{subfigure}
    \begin{subfigure}{0.32\columnwidth}
        \centering
        \includegraphics[height=3cm,trim=12cm 4.5cm 12cm 4.5cm, clip]{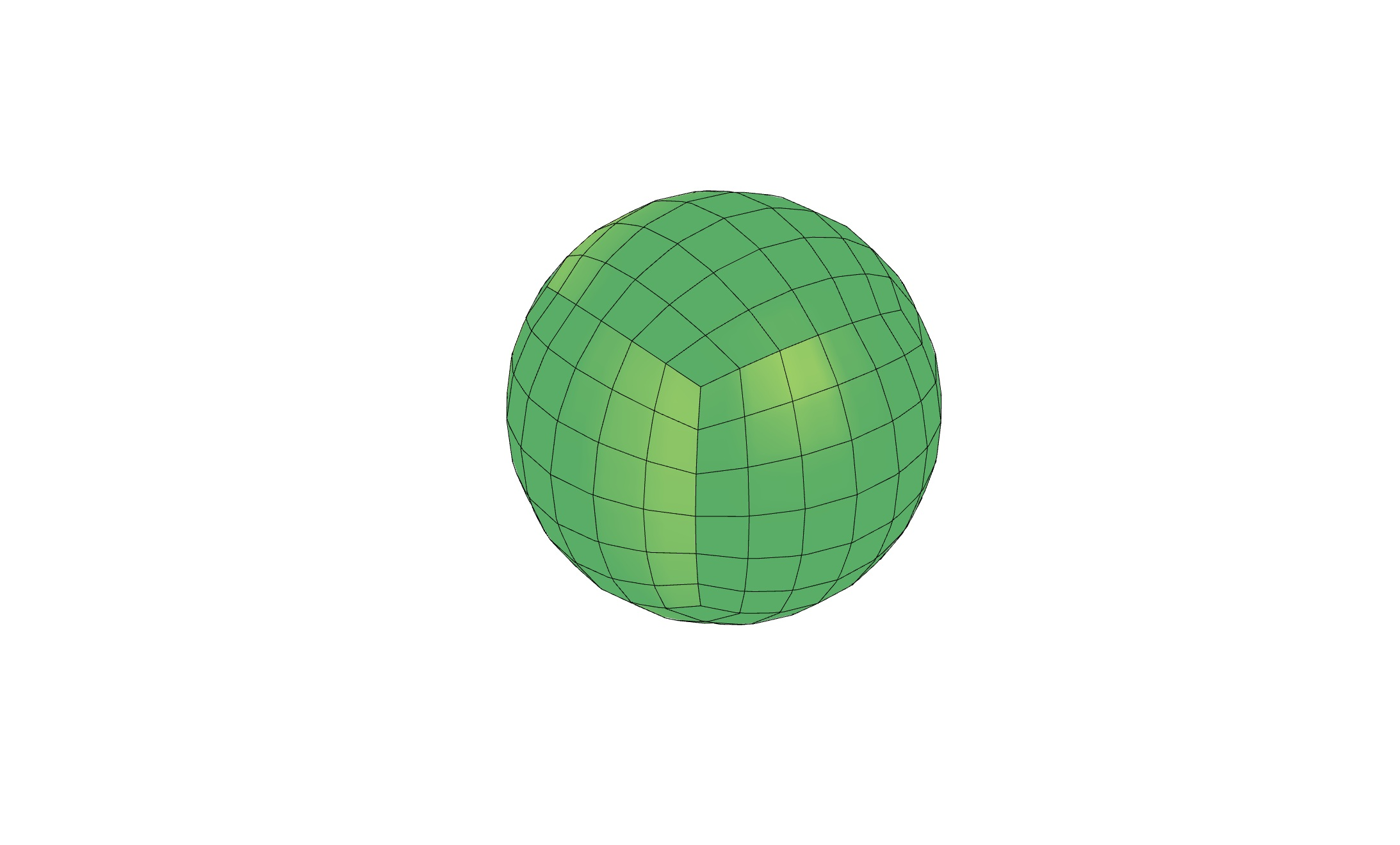}
         \subcaption{Mesh size $h/2$}\label{fig:sphere_approx2}
    \end{subfigure}
    \caption{Sphere geometry described by (a) the exact NURBS mapping and (b, c) linear hexahedral mappings with mesh sizes $h$ and $h/2$.}
	\label{fig:sphere_geometry}
\end{figure}

Next, we investigate the impact of the higher-order geometry discretization. In particular, we use the same basis to approximate the function space, but we change the geometry description from the NURBS mapping, which is exact for the sphere, to  linear hexahedral elements. This introduces an error for the geometry modeling as depicted in~\autoref{fig:sphere_geometry}.
We observe in~\autoref{fig:low-order} that basis functions of degree $1$ work well on the approximated geometry, because the discretization error dominates the geometrical error. This is not the case for higher-order basis functions. Already for $p=2$, the convergence rate is quickly reduced by the approximate geometry modeling as expected from theory on higher-order meshes in finite elements~\cite{Strang_1973aa, Lenoir_1986aa}. This shows the need for higher-order geometry modeling to profit from higher-order convergence rates. The presented method based on isogeometric analysis, which combines higher-order geometry and function space models, is therefore well suited.\\

\begin{figure}
    \centering
    \begin{subfigure}[t]{0.49\textwidth}
        \centering
        \begin{tikzpicture}[scale=0.7]

\begin{axis}[tudalineplot,
height=6cm,
width = \linewidth,
axis line style = {line width=2pt},
at={(0.758in,0.481in)},
scale only axis,
xmode=log,
xmin=3,
xmax=7,
ymode=log,
ymin=0.005,
ymax=0.4,
ylabel style={font=\color{white!15!black}},
ylabel={$\varepsilon$},
xlabel={$1/h$},
axis background/.style={fill=white},
axis x line*=bottom,
axis y line*=left,
grid=major,
legend style={at={(1.45,0.7)},anchor=south east},
legend columns=1,
]

\addplot [color=TUDa-1b,  mark=*, dashed, line width=1.5pt]
  table[row sep=crcr]{2	0.3834\\
    3 0.2604\\
    4	0.1963\\
    5	0.1574\\
    6	0.1313\\
    7	0.1127\\
};
\addlegendentry{NURBS, $p=1$}

\addplot [color=TUDa-9c, mark=*, dashed, line width=1.5pt]
  table[row sep=crcr]{2	0.06505\\
    3	0.02679\\
	4	0.01445\\
	5	0.00909\\
	6	0.00626\\
};
\addlegendentry{NURBS, $p=2$}

\addplot [color=TUDa-3c, mark=*,line width=1.5pt]
  table[row sep=crcr]{2 0.3524 \\
3 0.2517 \\
4 0.1923 \\
5 0.1549 \\
6 0.1295 \\
7 0.1112 \\
};
\addlegendentry{Linear mesh, $p=1$}

\addplot [color=TUDa-7c, mark=*,line width=1.5pt]
  table[row sep=crcr]{2 0.2161 \\
3 0.1157 \\ 
4 0.0860 \\
5 0.0703 \\
6 0.0597 \\
7 0.0519 \\
};
\addlegendentry{Linear mesh, $p=2$}
\end{axis}
\end{tikzpicture}
   \caption{Convergence of the $H(\curl)$-seminorm error for spline basis functions of degree $p=1,2$ on the exact NURBS geometry and on a linear hexahedral geometry.}
        \label{fig:low-order}
    \end{subfigure}
    \hfill
    \begin{subfigure}[t]{0.49\textwidth}
        \centering
        \begin{tikzpicture}[scale=0.7]

\begin{axis}[tudalineplot,
height=6cm,
width = \linewidth,
axis line style = {line width=2pt},
at={(0.758in,0.481in)},
scale only axis,
xmode=log,
xmin=0.01,
xmax=1.7,
ymode=log,
ymin=0.001,
ymax=37,
ylabel style={font=\color{white!15!black}},
ylabel={$P_\mathrm{diss}$ (W)},
xlabel={$\delta/R$},
axis background/.style={fill=white},
axis x line*=bottom,
axis y line*=left,
grid=major,
legend style={at={(0,0)},anchor=south west},
legend columns=1,
]
\addplot [color=TUDa-1b, mark=*, line width=1.5pt]
table[row sep=crcr]{1.5915    0.0082 \\
    1.2490    0.0215 \\
    0.9802    0.0552 \\
    0.7692    0.1368 \\
    0.6036    0.3119 \\
    0.4737    0.6130 \\
    0.3717    1.0052 \\
    0.2917    1.4525 \\
    0.2289    2.0035 \\
    0.1797    2.7088 \\
    0.1410    3.5980 \\
    0.1106    4.7124 \\
    0.0868    6.1011 \\
    0.0681    7.8253 \\
    0.0535    9.9635 \\
    0.0420   12.6092 \\
    0.0329   15.8725 \\
    0.0258   19.9594 \\
    0.0203   25.3583 \\
    0.0159   33.1004 \\
};
\addlegendentry{Numerical results}

\addplot [color=black, dashed,line width=1.5pt]
table[row sep=crcr]{1.5915    0.0082 \\
    1.2490    0.0215 \\
    0.9802    0.0552 \\
    0.7692    0.1368 \\
    0.6036    0.3119 \\
    0.4737    0.6132 \\
    0.3717    1.0061 \\
    0.2917    1.4550 \\
    0.2289    2.0100 \\
    0.1797    2.7251 \\
    0.1410    3.6363 \\
    0.1106    4.7974 \\
    0.0868    6.2768 \\
    0.0681    8.1621 \\
    0.0535   10.5645 \\
    0.0420   13.6258 \\
    0.0329   17.5267 \\
    0.0258   22.4975 \\
    0.0203   28.8317 \\
    0.0159   36.903 \\
};
\addlegendentry{Analytical reference}
\end{axis}
\end{tikzpicture}
         \caption{Comparison of the Joule losses computed with the proposed numerical method and the analytical reference solution as a function of the skin depth.}
        \label{fig:freq_sweep}
    \end{subfigure}
    \caption{Impact of (a) the exact geometry modeling and (b) the operating frequency on the solution accuracy.}
    \label{fig:results_pair}
\end{figure}

Finally, we test the proposed method across a range of frequencies. We compute the Joule losses defined as
$$
P_\mathrm{diss} = \frac{1}{2}\rho\int_\Omega  \lvert\bJ\rvert^2 \mathrm{d}\Omega
$$ for different frequencies and compare again to the analytical values. Two effects occur at higher frequencies. First, the skin effect pushes the current to the surface of the conductor. The skin depth
$$
\delta = \sqrt{\frac{\rho}{\pi f \mu_0}}
$$
depends on the resistivity of the conductor and on the frequency. The mesh needs to be adapted accordingly to account for that. Secondly, the accurate computation of the $\mathbf L$-matrix gains relevance because it is multiplied by the frequency-dependent factor $\omega$ in the computation. Recall that it consists of the integral contributions from the kernel, which may be singular. We therefore also test the performance of the proposed integration technique by the Duffy transform. The same mesh with $83744$ \acp{DoF}, refined towards the surface, was used for all frequencies. In~\autoref{fig:freq_sweep}, we can see that even the method computes the losses accurately across the frequency range. At the smallest skin depth, which is about 1\% of the sphere radius, the relative error with this mesh is about 10\%.

\subsection{TEAM 7 benchmark}
\begin{figure}
    \center
    \begin{subfigure}{0.39\columnwidth}
        \includegraphics[height=5cm, trim = 6cm 2cm 6cm 4cm,  clip]{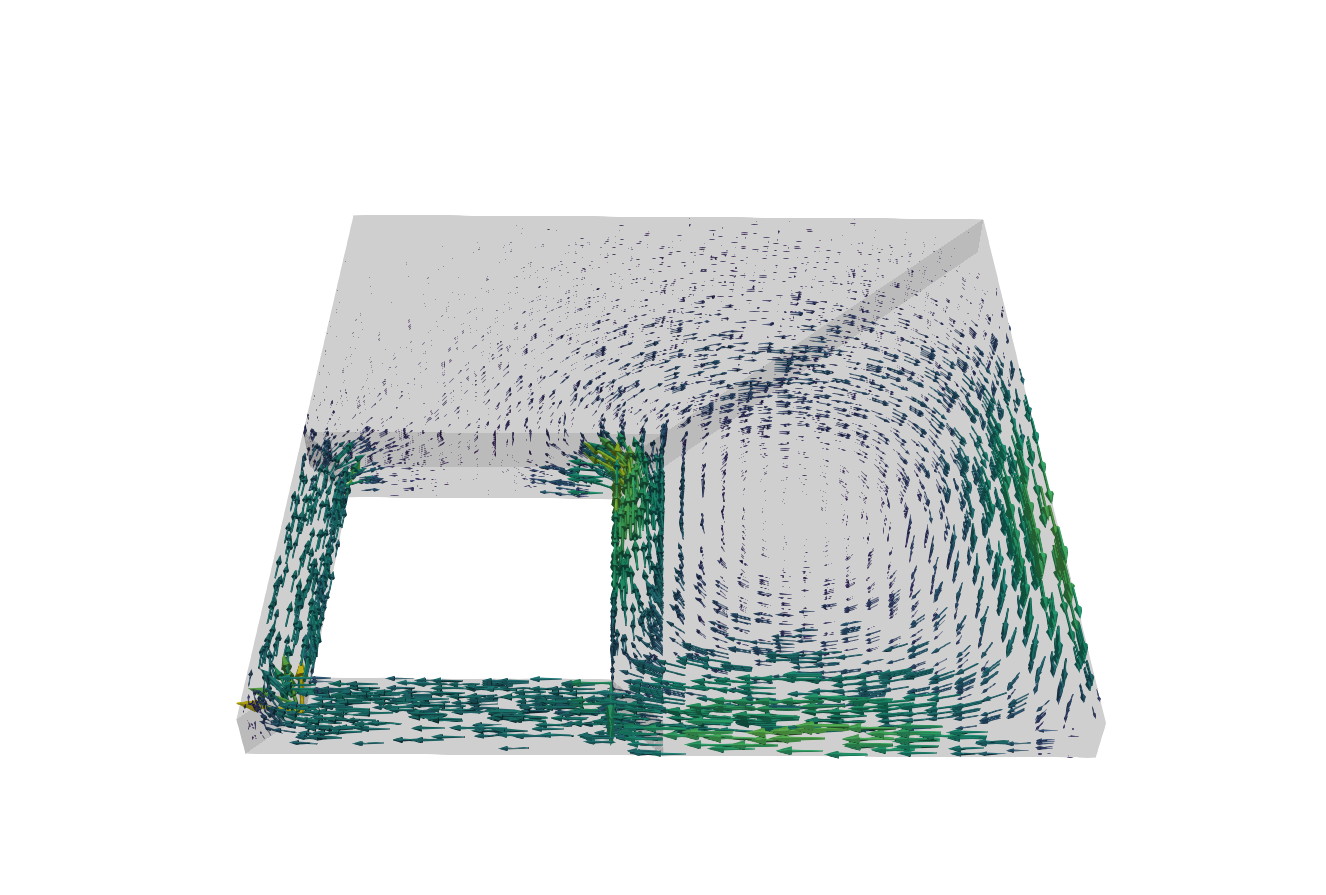}
        \subcaption{Direction of the currents $\bJ$.}\label{fig:team7_glyph}
     \end{subfigure} 
     \begin{subfigure}{0.42\columnwidth}
        \includegraphics[height=5cm, trim = 6cm 2cm 7.5cm 4cm,clip]{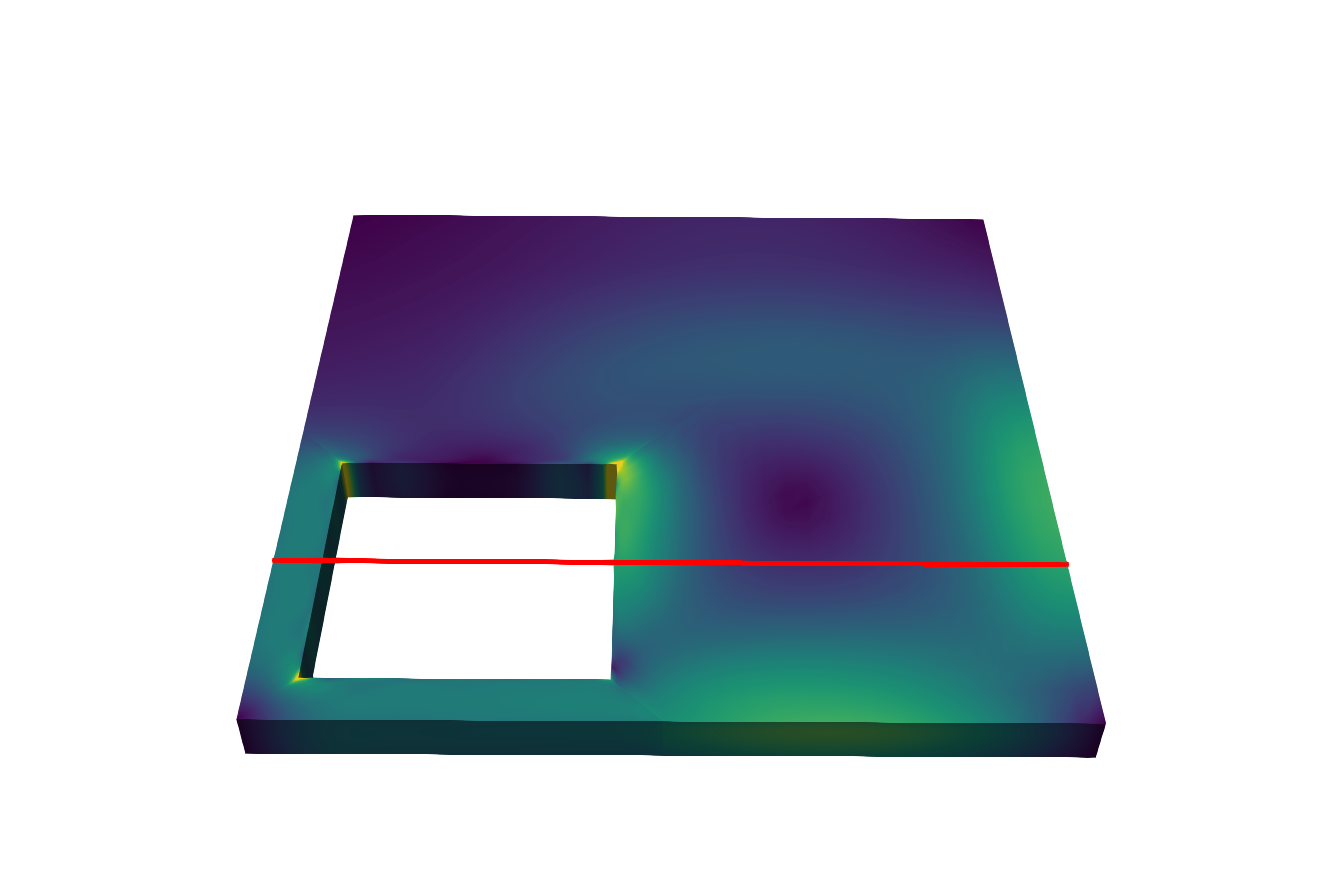}
        \subcaption{Magnitude $\lvert\bJ\rvert$ of the eddy currents.}\label{fig:team7_field}
    \end{subfigure}
    \begin{subfigure}{0.17\columnwidth}
        \begin{tikzpicture}
            \node at (-2,0) {\includegraphics[height=5cm,trim=50cm 6cm 9cm 6cm, clip]{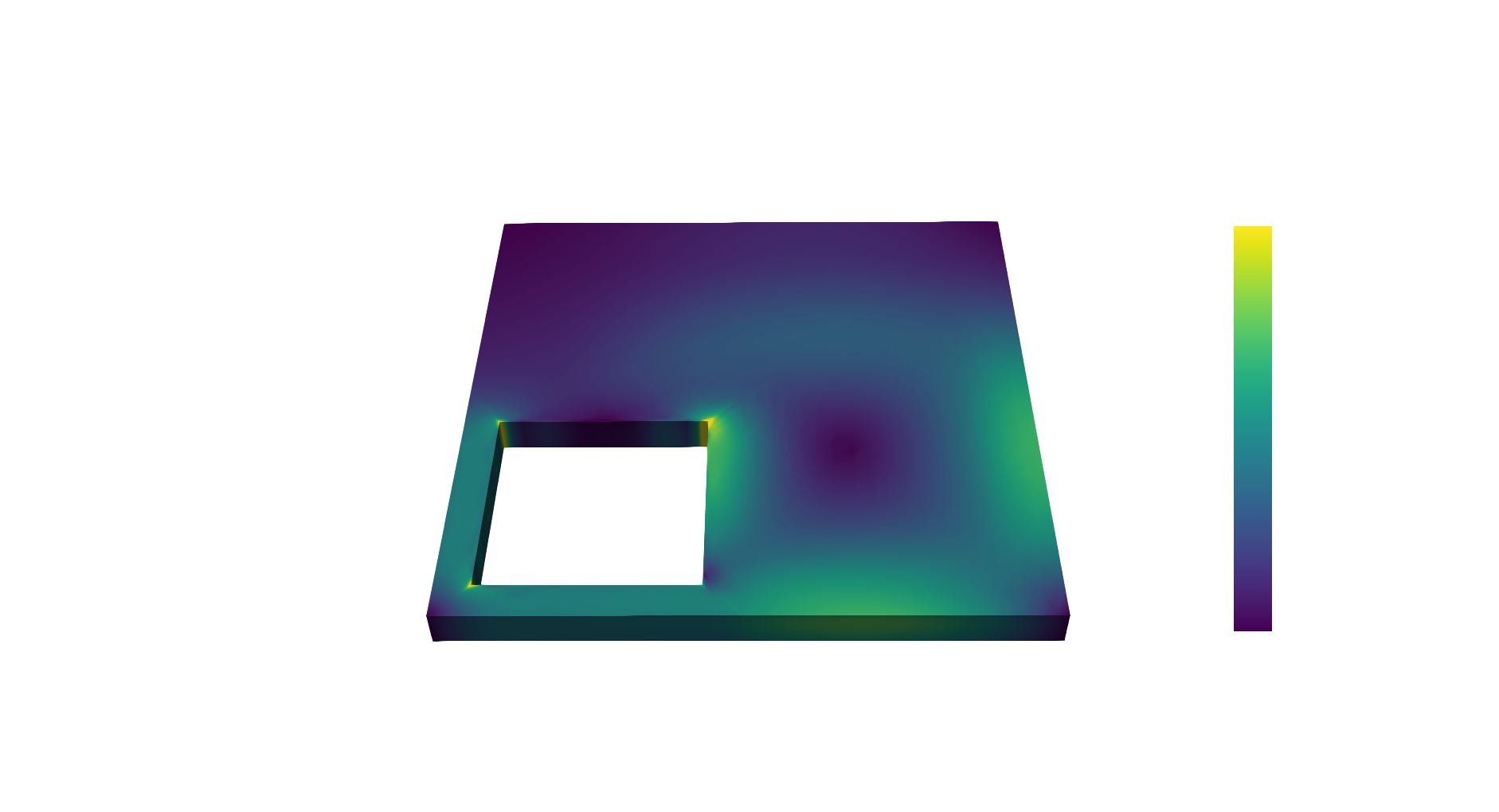}};
               \foreach \i in {0,0.3,...,1.51}{
            	\draw (-1.55,4/3*1.86*\i-2.07)--++(7pt,0) node [pos=1,anchor=west] {\small$\pgfmathprintnumber[fixed,precision=1]{\i}\cdot 10^6$};
            }
            \node [anchor=west] at (-1.7,2.25) {$\lvert\bJ\rvert$ (\si{A\per\meter\squared})};
        \end{tikzpicture}
        \subcaption*{}
       \label{fig:team7_legend}
    \end{subfigure}
  \caption{Eddy currents $\bJ$ in the conducting plate at $t=\SI{0}{s}$, computed with basis functions of degree $p=3$. The red line in (b) markes the evaluation line of~\autoref{fig:team7J}.} 
    \label{fig:team7field}
\end{figure}
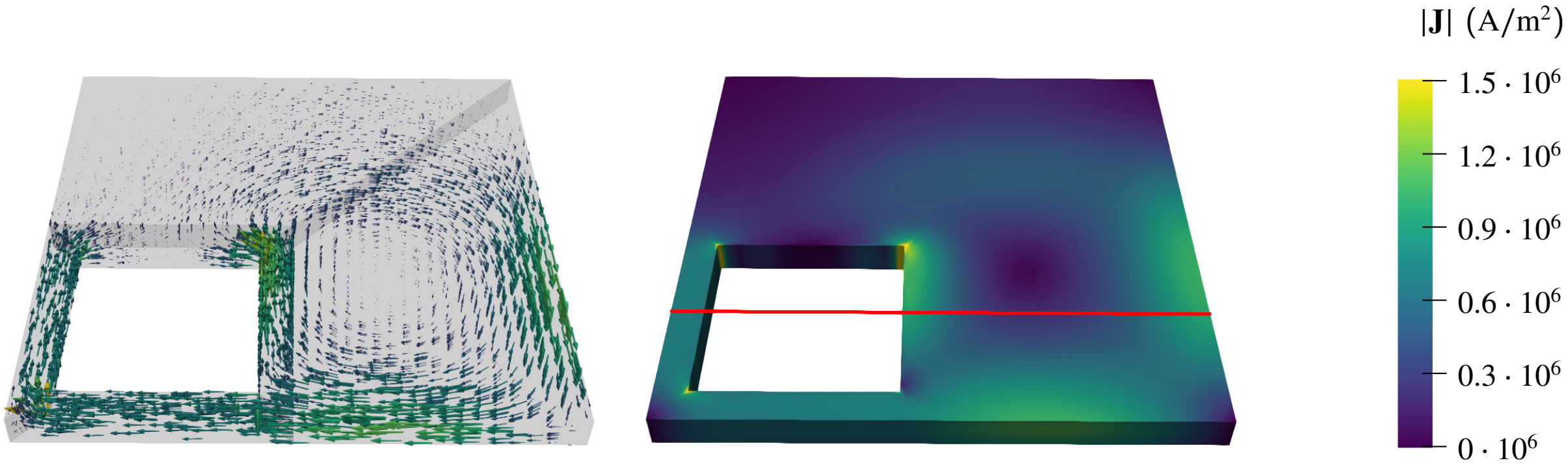

\begin{figure}
    \centering
    \begin{subfigure}{0.48\textwidth} 
        \centering 
        \includegraphics[height=4.5cm]{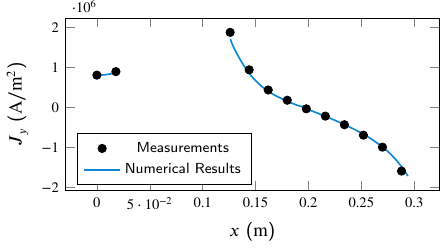}
        \caption{$y$-component of the eddy currents evaluated on the line $y=\SI{72}{\milli\meter}$, $z=\SI{19}{\milli\meter}$ in the conductor.} 
        \label{fig:team7J} 
    \end{subfigure} 
        \hfill 
    \begin{subfigure}{0.48\textwidth} 
        \centering 
         \includegraphics[height=4.5cm]{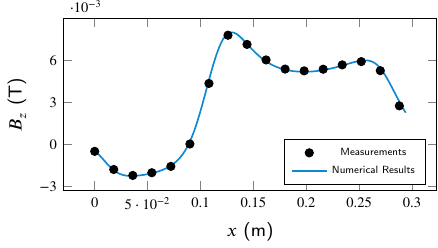}
        \caption{$z$-component of the magnetic flux density evaluated on the line $y=\SI{72}{\milli\meter}$, $z=\SI{34}{\milli\meter}$ in the air domain.} 
        \label{fig:team7B} 
    \end{subfigure} 
    \caption{Comparison of the numerical results with the measurements of \cite{Fujiwara_1990aa} for degree $p=3$.}
    \label{fig:team7comparison} 
\end{figure}

Finally, to validate our implementation on multiply connected domains, we compare our numerical results against a standard measurement benchmark for 3D eddy currents, the TEAM 7 problem \cite{Fujiwara_1990aa}. A rectangular conducting plate with an off-centre hole is placed in a non-uniform magnetic field, generated by a coil above the plate with a sinusoidal excitation of maximum amplitude $\SI{2742}{\ampere}\mathrm{t}$ at $f=\SI{50}{\hertz}$. More details on the geometrical setup can be found in~\cite{Fujiwara_1990aa}. In our formulation in~\eqref{eq:weak_T}, the source enters the right-hand side as a magnetic vector potential. The contribution can be computed from the source current by evaluating the Biot-Savart law in \eqref{eq:biotsavart}. No mesh of the coil is required. The geometry of the conductor is discretized with $6$ patches and $1296$ elements, and the total number of basis functions of degree $p=3$ is $10664$. Since there is a single hole, there is only one cohomology generator. It is described by a linear combination of $N_h=32$ basis functions of $S^1_p(\Omega)$. After removing the \acp{DoF} associated with the Dirichlet boundary conditions and applying the tree-cotree gauge, we are left with $5540$ unknowns for $\bt$ and one independent current $i$. The eddy currents excited in the conductor, computed with the
$\bT$-formulation, are shown in~\autoref{fig:team7field}. We compare the results with the measurements by evaluating the $y$-component $\bJ_y$ of the eddy currents along the evaluation line on the conductor, i.e., $y=\SI{72}{\milli\meter}$, $z=\SI{19}{\milli\meter}$, as proposed in~\cite{Fujiwara_1990aa,Passarotto_2022aa}. The eddy currents are computed as a complex quantity, for visualization we compute a real quantity corresponding to $\bJ_y$ by following the definition in~\cite{Fujiwara_1990aa} 
$$
 \chi = \operatorname{sign}(\chi_r) \sqrt{\chi_r^2+\chi_i^2},
$$
where $\chi_r$ and $\chi_i$ are respectively the real and imaginary parts of $\chi$. \autoref{fig:team7J} shows good agreement between the computed and the measured eddy currents on the conductor. We also compare the $z$-component of the magnetic flux density $B_z$ along the evaluation line in air, i.e., $y=\SI{72}{\milli\meter}$, $z=\SI{34}{\milli\meter}$. The total magnetic flux density is computed as the sum of the source field and the field generated by the induced eddy currents. Both contributions are computed via the Biot-Savart law in \eqref{eq:biotsavart} from the current densities $\bJ_\mathrm{s}$ and $\bJ = \curl \bT$. The result is shown in~\autoref{fig:team7B}. Again, the numerical values are in good agreement with the measurements.

\section{Conclusions}
\label{sec:conclusions}
This paper proposes a method that combines isogeometric analysis with a volume integral formulation for eddy current problems. The method can represent many geometries exactly and supports higher-order function spaces. The formulation is based on the current vector potential, the $\bT$-formulation, which enforces the solenoidal condition of the current density. It requires a tree-cotree gauge and, for multiply connected domains, the detection of independent current loops with tools from cohomology theory. Both are applied on the linear control mesh. As semi-analytical approaches do not extend to higher-order basis functions, singular integrals are treated by the Duffy transformation in the isogeometric setting. It was applied to all singular elements, including but not limited to self interactions. Well-posedness of the continuous problem was shown, and error estimates were derived for the approximation with spline spaces. The obtained rates are the same as for differential methods. Numerical experiments on the academic benchmark of a conducting sphere confirmed the derived convergence rates.  On an academic benchmark with challenging kernels, the Duffy transformation converged quickly to the reference solution, and the method gave precise results for the actual eddy current problem over a wide frequency range. The higher-order method reduced the number of \acp{DoF} by several orders of magnitude compared to linear function spaces. The topology treatment was validated on the TEAM 7 problem, where the computed results agree well with the measurements. 
\printcredits

\subsection*{Acknowledgements}
\noindent The authors thank Gérard Meunier and Rafael Vázquez for the fruitful discussions. This work was supported by the Graduate School CE at TU Darmstadt, the IRGA program of Université Grenoble Alpes, the German Research Foundation (DFG) and the Austrian Science Fund (FWF) through the Collaborative Research Centre/Transregio TRR 361/F90 CREATOR (DFG Project-ID 492661287).

\section*{Declaration of generative AI and AI-assisted technologies in the manuscript preparation process}
During the preparation of this work the authors used Claude Sonnet 5.5 (Anthropic) to improve the language and phrasing of the manuscript (grammar, spelling, style), to check the consistency of notation and structure, to assist with LaTeX formatting and the preparation of figures, and to review and refactor code. After using this tool, the authors reviewed and edited the content as needed and take full responsibility for the content of the published article.

\begin{acronym}
	\acro{ACA}{Adaptive Cross Approximation}
	\acro{BEM}{Boundary Element Method}
	\acro{CAD}{Computer-Aided Design}
	\acro{DoF}{degree of freedom}
	\acroplural{DoF}[DoFs]{degrees of freedom}
    \acro{DT}{Duffy Transformation}
	\acro{EFIE}{electric field integral equation}
	\acro{FEM}{Finite Element Method}
	\acro{FMM}{Fast Multipole Method}
    \acro{GPS}{Gauss-point shift}
	\acro{IGA}{Isogeometric Analysis}
	\acro{MCA}{mesh current analysis}
	\acro{NURB}{Non-Uniform Rational B-Spline}
	\acroplural{NURBS}[NURBS]{Non-Uniform Rational B-Splines}
	\acro{PEEC}{Partial Element Equivalent Circuit}
	\acro{VIM}{Volume Integral Method}
\end{acronym}

\end{document}